\documentclass[final,12pt]{amsart}

\usepackage{amsmath,amssymb,esint,mathrsfs}
\usepackage{graphicx,xcolor,microtype,needspace,comment}
\usepackage[final]{hyperref}
\allowdisplaybreaks[4]
\hypersetup{hidelinks,
    pdftitle={Local entropy and pseudolocality for complete Ricci flows}
}
\theoremstyle{remark}
\numberwithin{equation}{section}
\newtheorem{theorem}{Theorem}[section]

\newtheorem{lemma}[theorem]{Lemma}
\newtheorem{proposition}[theorem]{Proposition}
\newtheorem{corollary}[theorem]{Corollary}
\newtheorem{remark}[theorem]{Remark}

\DeclareMathOperator{\Ric}{Ric}
\DeclareMathOperator{\Rm}{Rm}
\DeclareMathOperator{\diver}{div}
\DeclareMathOperator{\grad}{grad}
\DeclareMathOperator{\supp}{supp}
\DeclareMathOperator{\tr}{tr}
\DeclareMathOperator{\inj}{inj}
\DeclareMathOperator{\Vol}{Vol}
\DeclareMathOperator{\VolB}{VolB}
\DeclareMathOperator{\Area}{Area}

\author[S. Huang]{Shaochuang Huang}
\address[Shaochuang Huang]{School of Science, Shenzhen Campus of Sun Yat-sen
        University, No. 66, Gongchang Road, Guangming District, Shenzhen,
        Guangdong 518107, P. R. China.}
\email{huangshch23@mail.sysu.edu.cn}
\thanks{S. Huang is partially supported by a regular fund from Shenzhen Science
        and Technology Program No. JCYJ20240813151005007 and a start-up
        fund from SYSU}

\author[Z. Peng]{Zhuo Peng}
\address[Zhuo Peng]{School of Science, Shenzhen Campus of Sun Yat-sen
        University, No. 66, Gongchang Road, Guangming District, Shenzhen,
        Guangdong 518107, P. R. China.}
\email{pengzh55@mail2.sysu.edu.cn}

\begin{document}
\title[Local entropy and pseudolocality]{Local entropy and pseudolocality
        for complete Ricci flows}

\begin{abstract}
We extend Wang's pseudolocality theorem to arbitrary smooth complete Ricci flows without any a priori curvature bound on the flow, by combining the energy and entropy estimates from our earlier work on global pseudolocality with his local entropy method. A lower bound sufficiently close to zero for the local entropy of the initial metric on suitable balls and scales gives curvature, volume ratio and injectivity radius estimates on the corresponding evolving balls. The main analytic step is to establish weighted versions of our estimates for the conjugate heat equation and use them to prove Wang's differential Harnack inequality for local entropy minimizers under a scalar curvature lower bound. We remove the scalar curvature  assumption by shifting the initial time and comparing local entropies uniformly over the relevant scales. In particular, the pseudolocality theorems of Perelman and of Tian and Wang hold in this generality. We also obtain a local version of our earlier theorem under lower bounds for the Ricci curvature and the injectivity radius on an initial ball.
\end{abstract}

\enlargethispage{2pt}
\maketitle

\section{Introduction}
\label{sec:introduction}

In Perelman's seminal work \cite{Perelman0211}, he proved that a lower bound
        for the scalar curvature and an almost Euclidean isoperimetric
        inequality on an initial ball give a curvature estimate in a definite
        small time interval on a smaller region of a compact Ricci flow, which
        was named \emph{pseudolocality theorem} by Perelman.
Chau, Tam and Yu \cite[Theorem~8.1]{CTY11CJM} extended this result to complete
        noncompact Ricci flows with bounded curvature.
Tian and Wang \cite[Theorem~3.1]{TW15JAMS} proved a pseudolocality theorem
        assuming almost nonnegative Ricci curvature on the initial ball and
        almost Euclidean volume of that ball.

Wang \cite{Wang18CambJ} defined the local entropy of a domain by restricting
        Perelman's $\mathcal W$-functional \cite[Section~3.1]{Perelman0211} to
        normalized functions supported in that domain and taking the infimum.
The corresponding logarithmic Sobolev variational problem goes back to Rothaus
        \cite{Rothaus81JFA}, who proved the existence of minimizers on bounded
        smooth domains.
Q.~S.~Zhang \cite{Zhang12JFA} used the logarithmic Sobolev constant of a domain
        to study extremals on noncompact manifolds.

The initial assumptions of Perelman and those of Tian and Wang both give a
        lower bound close to zero for the local entropy on suitable balls and
        scales.
Wang's pseudolocality theorem in terms of this lower bound unifies the two
        results \cite[Theorem~1.2 and Corollaries~4.11--4.12]{Wang2010}.
Chan, Ma and Zhang \cite[Theorem~1.13]{CMZ23JFA} gave another proof of Wang's
        theorem using estimates for the pointed Nash entropy and Bamler's
        $\varepsilon$-regularity theorem \cite[Theorem~10.3]{Bamler2008}.
Both works \cite{Wang2010,CMZ23JFA} assume a global curvature bound on each
        compact positive-time interval.
In this paper, we remove this assumption and prove his theorem for arbitrary
        smooth complete Ricci flows.

For an open set $\Omega\subset M$ and $\tau>0$,
        the local entropy $\mu(\Omega,g,\tau)$ is the infimum of
\[
    \mathcal W(\Omega,g,\varphi,\tau)
        :=\int_\Omega\left(4\tau|\nabla\varphi|_g^2
            +\tau\mathcal R_g\varphi^2-\varphi^2\log\varphi^2\right)\,d\mu_g
            -n-\frac n2\log(4\pi\tau)
\]
over nonnegative $\varphi\in C_c^\infty(\Omega)$ normalized by
        $\int_\Omega\varphi^2\,d\mu_g=1$.
Let $\nu(\Omega,g,\tau):=\inf_{0<s\le\tau}\mu(\Omega,g,s)$.
For $\Omega\subset\subset M$, this definition agrees with Wang's
        definition using normalized nonnegative $W_0^{1,2}(\Omega)$ functions,
        see Section~\ref{sec:local-entropy}.

\begin{theorem}[Pseudolocality from local entropy]
    \label{thm:local-pseudolocality}
    Given $n\ge2$ and $\alpha\in(0,(100n)^{-1})$, there is a constant
            $\delta(n,\alpha)>0$ with the following property.
    Let $(M^n,g(t))$, $t\in[0,T]$, be a smooth complete Ricci flow
            with $g(0)=g_0$, and let $p\in M$.
    Suppose that
    \begin{equation}
        \label{eq:local-entropy-hypothesis}
        \mu\left(B_{g_0}(p,\delta^{-1}\sqrt\tau),g_0,\tau\right)
            \ge-\delta^2\quad\text{for all}\quad 0<\tau\le T.
    \end{equation}
    Then, for all $0<t\le T$ and $x\in B_{g(t)}(p,\alpha^{-1}\sqrt t)$, we have
    \begin{equation}
        \label{eq:local-conclusions}
        \begin{aligned}
            |\Rm|_{g(t)}(x)&\le\alpha t^{-1},\\
            \VolB_{g(t)}(x,\rho)
                &\ge(1-\alpha)\omega_n\rho^n
                &&\text{for all}\quad0<\rho\le\alpha^{-1}\sqrt t,\\
            \inj_{g(t)}(x)&\ge\alpha^{-1}\sqrt t.
        \end{aligned}
    \end{equation}
    In particular, these conclusions hold if
    \begin{equation}
        \label{eq:fixed-ball-hypothesis}
        \nu\left(B_{g_0}(p,\delta^{-1}\sqrt T),g_0,T\right)
            \ge-\delta^2.
    \end{equation}
\end{theorem}

The hypothesis of Theorem~\ref{thm:local-pseudolocality} involves only the
        initial metric on $B_{g_0}(p,\delta^{-1}\sqrt T)$.
No global lower bound for the scalar curvature is required.
Corollary~\ref{cor:local-isoperimetry} gives pseudolocality under Perelman's
        initial scalar curvature and isoperimetric assumptions.
Corollary~\ref{cor:local-ricci-volume} gives the corresponding result under the
        initial Ricci curvature and volume assumptions of Tian and Wang.
Both results hold without any a priori bound on the curvature of the flow.
Corollary~\ref{cor:local-ricci-injectivity} assumes lower bounds for the Ricci
        curvature and the injectivity radius on an initial ball.
When these bounds hold uniformly on $M$, applying the corollary at each point
        recovers our global pseudolocality theorem \cite[Theorem~1.1]{HP2610b}.

Recently, He and Yan \cite[Theorems~2.2 and~2.13]{HY2610a} proved
        pseudolocality for the $G_2$-Laplacian flow on compact manifolds at
        scales determined by a torsion bound.
They use the initial local $\mu$-entropy to bound the pointed Nash entropy at
        later spacetime points and then apply an $\varepsilon$-regularity
        theorem as in \cite{CMZ23JFA}.
They avoid using the differential Harnack inequality.
Their entropy estimate depends on a lower bound for the scalar curvature.
In this paper, we use the almost monotonicity of local $\mu$-entropy along the
        Ricci flow.
The main analytic step is to extend Wang's differential Harnack inequality for
        local entropy minimizers \cite[Theorem~4.2]{Wang18CambJ} to complete
        flows under a scalar curvature lower bound.
The resulting inequality (Theorem~\ref{thm:local-harnack}) has no error term
        depending on this bound.
The proof combines Wang's approach to local entropy minimizers with the energy
        and entropy estimates for the conjugate heat equation from our earlier
        work \cite{HP2610b}.
In particular, we adapt the vector field argument used there for Perelman's
        energy to obtain a weighted energy inequality, with a positive solution
        of the forward heat equation as the weight.

\medskip
\noindent\textbf{Strategy of the proof.}
We first prove Theorem~\ref{thm:local-pseudolocality} under the additional
        assumption of a global scalar curvature lower bound.
This is Proposition~\ref{prop:scalar-bounded-pseudolocality}, whose proof
        adapts the method by Wang~\cite[Sections~3--4]{Wang2010}.
Proposition~\ref{prop:curvature-improvement} gives a rough curvature bound of
        order $1/t$ on large balls about the base point.
Fix $0<t\le T$.
By Lemma~\ref{lem:local-entropy-transport}, the initial entropy bound at scale
        $t$ gives a lower bound close to zero at time $t/2$ and scale $t/2$.
Since the rough estimate also bounds the curvature by $C/t$ on the relevant
        balls throughout $[t/2,t]$, Lemma~\ref{lem:local-entropy-gap} gives the
        desired estimates at time $t$.

To prove Proposition~\ref{prop:curvature-improvement}, we first assume an upper
        Ricci bound on smaller balls about the base point.
If the estimate fails, the point-picking argument in
        Lemma~\ref{lem:quadratic-point-selection} gives a point
        $(\bar p,\bar t)$ with curvature norm
        $\bar{Q}=|\mathrm{Rm}|_{g(\bar t)}(\bar p)$ and a backward parabolic
        neighborhood on which $|\mathrm{Rm}|\le 4\bar{Q}$.
At time $\bar t-\bar{Q}^{-1}$, Lemma~\ref{lem:local-entropy-transport} gives an
        entropy lower bound at scale $\bar{Q}^{-1}$ on the ball about $\bar p$,
        using the initial entropy hypothesis at scale $\bar t$.
By applying Lemma~\ref{lem:local-entropy-gap} on this neighborhood, we have
        $|\mathrm{Rm}|_{g(\bar t)}(\bar p)<\bar{Q}/2$, which contradicts the
        definition of $\bar{Q}$.
On the smaller balls, the same argument strictly improves the curvature bound
        that ensures the required upper Ricci bound.
This rules out a first time of equality.
Lemma~\ref{lem:local-entropy-gap} follows by a compactness argument.
Hamilton's compactness theorem gives a complete limit, and Wang's entropy
        rigidity theorem identifies it as the static Euclidean flow from an
        intermediate time onward.

We next explain why the local entropy is almost monotone.
In our earlier work \cite{HP2610b}, global entropy monotonicity propagated the
        initial entropy lower bound.
In this paper, the initial bound is given only on a ball.
Following Wang \cite[Section~5]{Wang18CambJ}, we take a local entropy minimizer
        on a smooth domain in the final ball and evolve its square, extended by
        zero, backward by the conjugate heat equation.
At time zero the resulting density $u$ generally has positive mass outside the
        initial ball.
To obtain a test function there, we cut off $\sqrt u$ and normalize it in
        $L^2$.
After integration by parts, the main term is an average of the differential
        Harnack quantity with respect to the normalized cutoff density.
Global entropy monotonicity bounds its average with respect to $u$.
Theorem~\ref{thm:local-harnack} bounds the quantity pointwise by the final
        local entropy, so the same bound holds for the cutoff average.
The errors come from the distance cutoff, which can be controlled.
This yields the almost monotonicity of local entropy.

To prove Theorem~\ref{thm:local-harnack}, write $\mu$ for the local entropy of
        the final domain at scale $\tau$ and let $\theta(t)=\tau+T-t$.
In terms of the conjugate heat solution $u$, the desired inequality is
\[
    v:=\bigl\{\theta(\mathcal R-2\Delta\log u-|\nabla\log u|^2)
            -\log u-\tfrac n2\log(4\pi\theta)-n-\mu\bigr\}u\le0.
\]
Fix $s<T$.
It suffices to test $v(s)$ against each nonnegative $\psi\in C_c^\infty(M)$.
Wang integrates Perelman's evolution formula for $v$ against a forward heat
        kernel \cite{Perelman0211,Wang18CambJ}.
In this paper, we take the forward heat solution $h$ with $h(s)=\psi+\eta$,
        where $\eta>0$ keeps the weight bounded away from zero.

Under our scalar curvature lower bound, we estimate the energy and entropy
        terms of the weighted $\mathcal W$-functional separately.
To see how the weighted energy arises, consider the term multiplied by $\theta$
        in $v$.
Expanding $\Delta\log u$ gives the pointwise identity
\[
    u\bigl(\mathcal R-2\Delta\log u-|\nabla\log u|^2\bigr)
    =u\bigl(\mathcal R+|\nabla\log u|^2\bigr)-2\Delta u.
\]
The first term on the right is the density of Perelman's energy $F$.
When $h\equiv1$, the Laplacian term contributes nothing after integration by
        parts, and we recover $F$.
For a general weight $h$, integration by parts in
        $-2\int_M h\Delta u\,d\mu_{g(t)}$ transfers the Laplacian to $h$.
This gives the weighted energy
\[
    F^h(t)=\int_M\bigl\{h(\mathcal R+|\nabla\log u|^2)-2\Delta h\bigr\}
            u\,d\mu_{g(t)}.
\]
In this form $F^h$ involves only first derivatives of $u$, so we can define it
        before establishing the integrability of $\Delta\log u$.
With this definition, the integral of $hv$ is formally the weighted entropy
        $\mathcal W^h$ minus $\mu\int_M hu\,d\mu_{g(t)}$.

To prove the weighted energy inequality in
        Proposition~\ref{prop:weighted-energy}, we adapt the vector field
        argument of \cite{HP2610b}.
Using Dirichlet solutions on an exhaustion of $M$, we obtain an integral
        inequality for an evolving vector field $X$ in
        Proposition~\ref{prop:weighted-vector}.
The weight introduces a mixed term involving $\grad h$ and $X+\grad\log u$.
To control it, we divide the time interval into short subintervals.
At each left endpoint we choose a smooth compactly supported vector field
        approximating $-\grad\log u$ and evolve it by the vector heat equation
        on that subinterval.
On each subinterval, the increase of the unweighted energy controls the growth
        of the squared approximation error.
These increases sum to $F(t)-F(s)$, so after integration in time their
        contribution tends to zero as the partition is refined.
The remaining square gives the weighted energy inequality and, in particular,
        the monotonicity of $F^h$.

By combining this weighted energy inequality with the identity for the weighted
        Boltzmann--Shannon entropy in Proposition~\ref{prop:weighted-H}, we
        obtain the monotonicity of $\mathcal W^h$ in
        Proposition~\ref{prop:weighted-W}.
We apply it to smooth approximations of the terminal minimizer.
In the limit, the Euler--Lagrange equation and Green's formula give
        $\mathcal W^h(T)=\mu\int_M h(T)u(T)\,d\mu_{g(T)}$.
Letting $\eta\to0^+$, we obtain $\int_M\psi v(s)\,d\mu_{g(s)}\le0$.
Since $\psi$ and $s$ are arbitrary, $v\le0$ on $M\times[0,T)$.

Finally, we start the flow at time $\varepsilon>0$.
Chen's estimate \cite{Chen09JDG} gives a uniform scalar curvature lower bound
        on $[\varepsilon,T]$, and the constants in our geometric estimates are
        independent of this bound.
Using smooth convergence on compact sets,
        Lemma~\ref{lem:local-entropy-metric-comparison} compares the local
        entropies at times $\varepsilon$ and zero after a small change of the
        entropy parameter, with an error tending to zero uniformly over all
        scales.
Thus we can apply Proposition~\ref{prop:scalar-bounded-pseudolocality} to the
        shifted flow.
By letting $\varepsilon\to0^+$, we obtain
        Theorem~\ref{thm:local-pseudolocality}.

\medskip

Throughout the paper, manifolds and Riemannian metrics are smooth, and
        manifolds are connected and without boundary.
Ricci flows are smooth locally in space and up to every included time
        endpoint, and every time slice is complete.
We write $\omega_n$ for the volume of the Euclidean unit ball,
        $\Vol_g$ and $\Area_g$ for Riemannian volume and hypersurface
        area, and $g_{\mathrm E}$ for the Euclidean metric.
We denote $\VolB_g(p,r):=\Vol_g(B_g(p,r))$.
The symbols $\nabla$, $\Ric$, $\Rm$, and $\mathcal R$ denote the
        Levi-Civita connection, Ricci tensor, full curvature tensor,
        and scalar curvature, respectively.
For a function $v$, we write $\nabla v=dv$ for its differential,
        $\grad_g v=(dv)^{\sharp_g}$ for its gradient vector field,
        and $\nabla^2v=\nabla dv$ for its Hessian.
For fixed $v$, the differential $dv$ is independent of the metric.
The scalar and rough Laplacians use the convention $\Delta_g=\tr_g\nabla^2$.
For a Ricci flow $g(t)$, we denote
\[
    \Box:=\partial_t-\Delta_{g(t)},
    \qquad
    \Box^*:=-\partial_t-\Delta_{g(t)}+\mathcal R_{g(t)},
\]
where $\Box^*$ is the formal adjoint with respect to $d\mu_{g(t)}\,dt$.
Spatial operators, curvature tensors, tensor norms, inner products,
        and volume measures at time $t$ are taken with respect to $g(t)$
        unless otherwise stated.
We omit metric and time subscripts and arguments when they are clear
        from the context.
When a tensor and its norm are defined using the same metric, we write,
        for example, $|\Rm|_g:=|\Rm_g|_g$ and $|\Ric|_g:=|\Ric_g|_g$.
When acting on vector fields, $\Ric$ denotes the endomorphism obtained
        by raising one index.
We use this endomorphism also in sums and inner products with
        $\nabla X$ or $\nabla\grad v$, all viewed as $(1,1)$-tensors.
We write $\operatorname{Id}$ for the identity endomorphism of $TM$.
For a $(1,1)$-tensor $A$, $A^*$ denotes its metric adjoint and
        $\diver A$ its vector-valued divergence.
Lowering the vector index identifies $\nabla\grad v$ with $\nabla^2v$
        and preserves tensor norms, so the squared norms in the energy
        inequalities below agree with the covariant expressions
        in \cite{HP2610b}.

The paper is organized as follows.
Section~\ref{sec:analytic-inputs} recalls the heat equation, energy and
        entropy estimates from \cite{HP2610b}, and the properties of local
        entropy minimizers.
Section~\ref{sec:weighted-entropy} treats the weighted energy,
        Boltzmann-Shannon entropy and $\mathcal W$-entropy in succession,
        and proves the differential Harnack inequality.
Section~\ref{sec:local-pseudolocality} establishes almost monotonicity of
        local entropy, a local entropy gap and the curvature estimates.
It then proves pseudolocality under a scalar curvature lower bound and
        removes that assumption using a local entropy estimate
        uniform over the relevant scales.
Section~\ref{sec:geometric-consequences} proves the geometric corollaries of
        Theorem~\ref{thm:local-pseudolocality}.

\medskip

{\bf AI disclosure statement.}
The authors' earlier energy and entropy estimates~\cite{HP2610b} led them
        to expect that Wang's local entropy argument in
        Part~B~\cite{Wang2010} could be adapted to prove pseudolocality
        without an a priori global curvature bound on the flow.
The authors used ChatGPT-6 Astra in mathematical discussions primarily
        to work through and cross-check lengthy calculations and to test
        proposed arguments under the hypotheses of this paper.
They verified the details, 
        formulated the final statements of the theorems and wrote the
        manuscript.
The authors take full responsibility for the mathematical content and the final presentation.

\section{Preliminaries}
\label{sec:analytic-inputs}

We begin with a scalar curvature lower bound and a maximum principle
        for complete Ricci flows.
We then recall the heat equation estimates and integral inequalities and
        identities from \cite[Section~2]{HP2610b}, followed by the energy
        and entropy estimates from \cite[Section~3]{HP2610b}.
Finally, we collect the properties of local entropy and its minimizers
        needed in the weighted inequalities and the pseudolocality argument.

For the estimates below and in the next two subsections, let
        $(M^n,g(t))$, $t\in[0,T]$, be a complete Ricci flow.
Chen's estimate \cite[Corollary~2.3~(i)]{Chen09JDG} states that
        if $\mathcal R_{g(0)}\ge-K_*$ for some $K_*\ge0$, then
\[
    \mathcal R_{g(t)}\ge-\frac{K_*}{1+2K_*t/n}\ge-K_*
    \quad\text{on}\quad M\times[0,T].
\]
Without any initial scalar curvature lower bound, we still have
\begin{equation}
    \label{eq:scalar-lower-bound-2}
    \mathcal R_{g(t)}\ge-\frac{n}{2t}
    \quad\text{on}\quad M\times(0,T].
\end{equation}
The following maximum principle follows from
        \cite[Proposition~2.1]{HP2610a}, see also
        \cite[Proposition~2.2]{HP2610b}.
Let $0\le s<T$, $K\ge0$, and $\beta>0$.
If $w\in C(M\times[s,T])$ is smooth for $t>s$, $w(\cdot,s)\le K$,
        and $\Box w\le-\beta w^2$ wherever $w>0$, then
\begin{equation}
    \label{eq:quadratic-maximum}
    w(x,t)\le\frac{K}{1+\beta K(t-s)}\le K
    \quad\text{on}\quad M\times[s,T].
\end{equation}

\subsection{Heat kernels, integral inequalities and identities}

A smooth exhaustion $\{\Omega_j\}$ of $M$ consists of smooth domains
        $\Omega_j\subset\subset\Omega_{j+1}\subset\subset M$
        with $\bigcup_j\Omega_j=M$.
If $M$ is compact, we take $\Omega_j=M$ for every $j$.
Let $K(x,t;y,s)$ be the minimal positive fundamental solution of
        $\Box$ for $0\le s<t\le T$, see
        \cite[Theorem~24.40 and (24.106)--(24.107)]{CGIKLN10Book}.
The conservation identity
\begin{equation}
    \label{eq:heat-conservation}
    \int_MK(x,t;y,s)\,d\mu_{g(s)}(y)=1
\end{equation}
follows from Kuwada and Philipowski \cite[Theorem~1]{KP11MathZ},
        see also \cite[Lemma~2.3]{HP2610b} for a direct proof.
For an open set $\Omega\subset M$, let
\[
    \mathscr S(\Omega,g):=\left\{\varphi\in C_c^\infty(\Omega)\ \middle|\
            \varphi\ge0,\quad\int_\Omega\varphi^2\,d\mu_g=1\right\}.
\]
Given $\phi\in\mathscr S(M,g(T))$, define
\begin{equation}
    \label{eq:conjugate-density}
    u(y,s):=\int_MK(x,T;y,s)\phi(x)^2\,d\mu_{g(T)}(x),
    \qquad 0\le s<T,
\end{equation}
and set $u(T):=\phi^2$.
Then $u$ is the minimal nonnegative solution of $\Box^*u=0$ with this
        terminal value, and $u>0$ for $t<T$.
Moreover,
\[
    \int_Mu(t)\,d\mu_{g(t)}=1,\qquad
    u(t)\to\phi^2=u(T)
    \quad\text{in }C^\infty_{\mathrm{loc}}(M)
    \quad\text{as}\quad t\to T^-.
\]
If $\mathcal R_{g(t)}\ge-K_*$ on $M\times[0,T]$ for some $K_*\ge0$, then
\begin{equation}
    \label{eq:conjugate-upper}
    0\le u(t)\le e^{K_*(T-t)}\sup\limits_M\phi^2
            \le e^{K_*T}\sup\limits_M\phi^2=:U
    \quad\text{on}\quad M\times[0,T].
\end{equation}
These properties of $u$ are established in \cite[Section~2.2]{HP2610b}.
For a measurable function $v$ with
        $v(\cdot,t)\in L^1(M,u(t)\,d\mu_{g(t)})$, write
\[
    [v]_t:=\int_Mv(x,t)u(x,t)\,d\mu_{g(t)}(x).
\]
For $v\ge0$, the same notation allows the value $+\infty$.
By \cite[Lemma~2.4]{HP2610b}, every nonnegative smooth solution $v$ of
        $\Box v=0$ on $M\times[0,T]$ satisfies
\begin{equation}
    \label{eq:heat-pairing-monotonicity}
    [v]_t\ge[v]_s\quad\text{for all}\quad0\le s<t\le T.
\end{equation}
For a tensor field $Y$ and a scalar function $v$, we denote
\[
    \|Y\|_{\infty,s}:=\sup_M|Y|_{g(s)},\qquad \|v\|_\infty:=\sup_M|v|.
\]
For a smooth vector field $X$, we consider
\[
    J_X(t):=[\mathcal R+2\diver X-|X|^2]_t,
\]
whenever the integrand belongs to $L^1(M,u(t)\,d\mu_{g(t)})$.

The following proposition collects the scalar curvature and vector field
        estimates used in this paper.

\begin{proposition}
    \label{prop:analytic-inputs}
    Suppose that $\mathcal R_{g(t)}\ge-K_*$ on $M\times[0,T]$
            for some $K_*\ge0$.
    The following statements hold.
    \begin{enumerate}
        \item[\textup{(\romannumeral1)}]
        The function $[\mathcal R]_t$ is nondecreasing on $[0,T]$
                and left-continuous on $(0,T]$, and satisfies
        \[
            [\mathcal R]_{t_2}-[\mathcal R]_{t_1}
            \ge2\int_{t_1}^{t_2}[|\Ric|^2]_\tau\,d\tau
            \quad\text{for}\quad0\le t_1<t_2\le T.
        \]
        In particular, $[|\mathcal R|]_t\le[\mathcal R]_T+2K_*<+\infty$.
        \item[\textup{(\romannumeral2)}]
        Given $s\in[0,T)$ and $X_s\in C_c^\infty(TM)$,
                there is a smooth solution of
        \begin{equation}
            \label{eq:vector-heat}
            \partial_tX=\Delta_{g(t)}X+\Ric_{g(t)}(X),
            \qquad X(s)=X_s,
        \end{equation}
        on $M\times[s,T]$ satisfying $|X|_{g(t)}\le\|X_s\|_{\infty,s}$.
        For every such solution, we have
        \begin{equation}
            \label{eq:divergence-bound}
            |\diver_{g(t)}X|\le\|\diver_{g(s)}X_s\|_\infty
                    +2\|X_s\|_{\infty,s}\sqrt{\mathcal R_{g(t)}+K_*}.
        \end{equation}
        It satisfies
        \begin{equation}
            \label{eq:Box-vector}
            \Box|X|_{g(t)}^2=-2|\nabla X|_{g(t)}^2,\qquad
            \Box\diver_{g(t)}X=2\langle\Ric,\nabla X\rangle_{g(t)}.
        \end{equation}
        The functions $t\mapsto[|X|^2]_t$ and $t\mapsto[\diver X]_t$
                are absolutely continuous on $[s,T]$, and, for
                $s\le t_1<t_2\le T$, satisfy
        \begin{align}
            [|X|^2]_{t_2}-[|X|^2]_{t_1}
            &=-2\int_{t_1}^{t_2}[|\nabla X|^2]_\tau\,d\tau,
                \label{eq:vector-pairing}\\
            [\diver X]_{t_2}-[\diver X]_{t_1}
            &=2\int_{t_1}^{t_2}[\langle\Ric,\nabla X\rangle]_\tau\,d\tau.
                \label{eq:divergence-pairing}
        \end{align}
        Moreover, $J_X(t)$ is finite for every $t\in[s,T]$, and,
                for $s\le t_1<t_2\le T$, we have
        \begin{equation}
            \label{eq:vector-F}
            J_X(t_2)-J_X(t_1)
                    \ge2\int_{t_1}^{t_2}[|\Ric+\nabla X|^2]_\tau\,d\tau.
        \end{equation}
    \end{enumerate}
\end{proposition}

\begin{proof}
    These statements follow from \cite[Proposition~2.5, Lemmas~2.6--2.7 and
            Proposition~2.8]{HP2610b}.
    The estimates and identities
            \eqref{eq:divergence-bound}--\eqref{eq:vector-F},
            together with the absolute continuity statements in
            \textup{(\romannumeral2)}, hold for every smooth solution
            of \eqref{eq:vector-heat} with the stated norm bound,
            as their proofs use only these properties of the solution.
\end{proof}

\subsection{Perelman's energy and Boltzmann-Shannon entropy}

With $u$ and $\phi$ as above, we recall the energy and entropy functionals used
        in \cite[Section~3]{HP2610b}.
Assume that $\mathcal R_{g(t)}\ge-K_*$ on $M\times[0,T]$ for some $K_*\ge0$.
For $0\le t<T$, define
\[
    I(t):=[|\nabla\log u|^2]_t,\qquad F(t):=[\mathcal R]_t+I(t),
\]
and set
\[
    I(T):=4\int_M|\nabla\phi|_{g(T)}^2\,d\mu_{g(T)},
    \qquad F(T):=[\mathcal R]_T+I(T).
\]
Whenever $u(t)\log u(t)\in L^1(M,d\mu_{g(t)})$, define
\[
    H(t):=-\int_Mu(t)\log u(t)\,d\mu_{g(t)}.
\]

\begin{proposition}
    \label{prop:energy-entropy-inputs}
    Suppose that $\mathcal R_{g(t)}\ge-K_*$ on $M\times[0,T]$
            for some $K_*\ge0$.
    The following statements hold.
    \begin{enumerate}
        \item[\textup{(\romannumeral1)}]
        The function $F$ is nondecreasing on $[0,T]$, and
        \[
            -K_*\le F(t)\le F(T),\qquad 0\le I(t)\le F(T)+K_*.
        \]
        Furthermore,
        \[
            \lim_{t\to T^-}I(t)=I(T),\qquad\lim_{t\to T^-}F(t)=F(T).
        \]
        For $s\le t<T$ and $X$ as in Proposition~\ref{prop:analytic-inputs}
                \textup{(\romannumeral2)},
        \begin{equation}
            \label{eq:score-gap}
            J_X(t)=F(t)-[|X+\grad\log u|^2]_t.
        \end{equation}
        \item[\textup{(\romannumeral2)}]
        For every $t\in[0,T]$, we have $u(t)\log u(t)\in L^1(M,d\mu_{g(t)})$.
        The function $H$ is absolutely continuous on $[0,T]$ and satisfies
        \begin{equation}
            \label{eq:unweighted-entropy}
            H(t)-H(s)=-\int_s^tF(\tau)\,d\tau
            \quad\text{for}\quad0\le s<t\le T.
        \end{equation}
    \end{enumerate}
\end{proposition}

\begin{proof}
    These statements follow from \cite[Propositions~3.1--3.2 and~3.4]{HP2610b}.
\end{proof}

We also use \cite[Lemma~3.3]{HP2610b} in the following form.
Let $0\le s<t\le T$ and let $v$ be bounded and smooth on $M\times[s,t]$.
For $s\le\tau<t$, define
\[
    q:=\partial_\tau v+\Delta_{g(\tau)}v
            +2\langle\nabla\log u,\nabla v\rangle_{g(\tau)}.
\]
If $\int_s^t[|q|]_\tau\,d\tau<+\infty$, then
\begin{equation}
    \label{eq:chain-pairing}
    [v]_t-[v]_s=\int_s^t[q]_\tau\,d\tau.
\end{equation}
Note that
\[
    \Box^*(uv)
    =-u(\partial_\tau v+\Delta v)
            -2\langle\nabla u,\nabla v\rangle
    =-uq,
\]
since $\Box^*u=0$.

\subsection{Local entropy and its minimizers}
\label{sec:local-entropy}

Let $(M,g)$ be a Riemannian manifold and $\Omega\subset M$ be open.
For $\varphi\in\mathscr S(\Omega,g)$ and $\tau>0$, define
\[
    \mathcal W(\Omega,g,\varphi,\tau):=\int_\Omega
        \left(4\tau|\nabla\varphi|_g^2+\tau\mathcal R_g\varphi^2
        -\varphi^2\log\varphi^2\right)\,d\mu_g-n-\frac n2\log(4\pi\tau),
\]
and define
\[
    \begin{aligned}
        \mu(\Omega,g,\tau)
        &:=\inf_{\varphi\in\mathscr S(\Omega,g)}
                \mathcal W(\Omega,g,\varphi,\tau),\\
        \nu(\Omega,g,\tau)
        &:=\inf_{0<s\le\tau}\mu(\Omega,g,s).
    \end{aligned}
\]
These are Perelman's entropy functionals
        \cite[Section~3.1]{Perelman0211}, localized to $\Omega$
        as in \cite[Section~2]{Wang18CambJ} by Wang.
We use smooth compactly supported test functions, as in
        \cite[Section~3.3]{HP2610b}, whereas Wang's definitions in
        \cite[Section~2, (2.1)--(2.4)]{Wang18CambJ} use nonnegative
        normalized functions in $W_0^{1,2}(\Omega)$.
For $\Omega\subset\subset M$, the two definitions of $\mu$ and $\nu$
        agree, see also the approximation argument in the proof of
        \cite[Lemma~4.2]{HP2610b}.
We omit $\Omega$ when $\Omega=M$.

For a probability density $u$ with respect to $d\mu_g$ satisfying
\[
    \sqrt u\in W^{1,2}(M,g)
    \quad\text{and}\quad
    \int_M\bigl(|\mathcal R_g|u+u|\log u|\bigr)\,d\mu_g<+\infty,
\]
we use the same integral formula to define $\mathcal W(g,\sqrt u,\tau)$
        without requiring compact support.

Domain monotonicity \cite[Proposition~2.1]{Wang18CambJ} states that,
        if $\Omega_1\subset\Omega_2$, then
\[
    \mu(\Omega_1,g,\tau)\ge\mu(\Omega_2,g,\tau),
    \qquad
    \nu(\Omega_1,g,\tau)\ge\nu(\Omega_2,g,\tau).
\]
For $\lambda>0$, it holds that
\[
    \mu(\Omega,\lambda g,\lambda\tau)=\mu(\Omega,g,\tau),
    \qquad
    \nu(\Omega,\lambda g,\lambda\tau)=\nu(\Omega,g,\tau).
\]
By Rothaus's result \cite[pp.~112--116]{Rothaus81JFA},
        for every smooth domain $\Omega\subset\subset M$ and $\tau>0$,
        $\mu(\Omega,g,\tau)$ is attained by a normalized function
        $\phi\in W_0^{1,2}(\Omega)$ which is positive and smooth in $\Omega$.
By \cite[Proposition~2.4]{Wang18CambJ}, we have
        $\phi\in C^{2,\beta}(\overline\Omega)$ for every $0<\beta<1$.
In particular, $\phi=0$ on $\partial\Omega$ and $|\nabla\phi|$ is bounded.
Its Euler-Lagrange equation is
\begin{equation}
    \label{eq:local-minimizer}
    -4\tau\Delta_g\phi+\tau\mathcal R_g\phi-\phi\log\phi^2
        -\left(n+\frac n2\log(4\pi\tau)\right)\phi
        =\mu(\Omega,g,\tau)\phi.
\end{equation}

\section{Weighted energy and entropy}
\label{sec:weighted-entropy}

Throughout this section, let $(M^n,g(t))$, $t\in[0,T]$, be a complete
        Ricci flow with $\mathcal R_{g(t)}\ge-K_*$ for some $K_*\ge0$.
Unless otherwise specified, $u$ is given by \eqref{eq:conjugate-density}
        with $\phi\in\mathscr S(M,g(T))$.
In Theorem~\ref{thm:local-harnack}, we instead take $\phi$ to be
        a Dirichlet minimizer for the local entropy, extended by zero.

We extend the energy and entropy inequalities of \cite{HP2610b} to
        integrals weighted by positive solutions of the heat equation,
        and derive a differential Harnack inequality for local entropy
        minimizers.
Such heat solutions serve as test functions in Perelman's proof of
        \cite[Corollary~9.3]{Perelman0211} and in Wang's argument for
        local entropy minimizers \cite[Lemma~4.6 and Theorem~4.2]{Wang18CambJ}.
For related integral estimates on complete noncompact flows with
        uniformly bounded curvature and its derivatives, see
        Chau, Tam and Yu \cite[Theorem~7.1]{CTY11CJM}.
Here the scalar curvature lower bound and approximation by Dirichlet
        solutions justify the required integrations by parts and
        terminal limits.

\subsection{Estimates for the heat and conjugate heat equations}

We first establish estimates for a positive heat solution $h$, which
        will serve as a weight in the energy and entropy inequalities.
We then approximate $u$ by Dirichlet solutions $u_j$ of the conjugate
        heat equation on a smooth exhaustion of $M$, and prove that
        the weighted space-time $L^2$ norm of $\nabla(u_j/u)$
        tends to zero, as stated in Lemma~\ref{lem:ratio-energy}.

\begin{lemma}
    \label{lem:caloric-weights}
    Let $\psi\in C_c^\infty(M)$ be nonnegative and let $\eta>0$ be a constant.
    Define
    \[
        h(x,t):=\eta+\int_MK(x,t;y,0)\psi(y)\,d\mu_{g(0)}(y),\qquad0<t\le T,
    \]
    and set $h(0):=\eta+\psi$.
    Then $h$ is a smooth solution of $\Box h=0$ on $M\times[0,T]$ and satisfies
    \begin{equation}
        \label{eq:weight-bounds}
        \eta\le h\le\eta+\|\psi\|_\infty.
    \end{equation}
    The vector field $\grad_{g(t)}h$ solves \eqref{eq:vector-heat}
            with initial value $\grad_{g(0)}\psi\in C_c^\infty(TM)$.
    Moreover, for all $t\in[0,T]$, we have
    \begin{align}
        |\nabla h|_{g(t)}&\le\|\nabla\psi\|_{\infty,0},
            \label{eq:weight-gradient}\\
        |\Delta_{g(t)}h|&\le\|\Delta_{g(0)}\psi\|_\infty
                +2\|\nabla\psi\|_{\infty,0}\sqrt{\mathcal R_{g(t)}+K_*},
            \label{eq:weight-laplacian}\\
        [h]_t&=\eta+[\psi]_0.
            \label{eq:weight-pairing}
    \end{align}
\end{lemma}

\begin{proof}
    The definition of $h$ and \eqref{eq:heat-conservation}
            imply $\Box h=0$ and \eqref{eq:weight-bounds}.
    Then
    \begin{align*}
        \partial_t\grad h
        &=\grad\partial_t h+2\Ric(\grad h)\\
        &=\grad\Delta h+2\Ric(\grad h)\\
        &=\Delta\grad h+\Ric(\grad h).
    \end{align*}
    Since $h(0)=\eta+\psi$, the initial value is $\grad_{g(0)}\psi$.

    To apply Proposition~\ref{prop:analytic-inputs}
            \textup{(\romannumeral2)} to $\grad h$, we first prove
            \eqref{eq:weight-gradient}.
    For any $C>(\eta+\|\psi\|_\infty)^2$, let
    \[
        w:=\frac{|\nabla h|^2}{C-h^2}.
    \]
    Then
    \[
        w(\cdot,0)\le\frac{\|\nabla\psi\|_{\infty,0}^2}
                {C-(\eta+\|\psi\|_\infty)^2}.
    \]
    Since $\Box h=0$, by the Bochner identity, it holds that
    \[
        \Box|\nabla h|^2=-2|\nabla^2h|^2.
    \]
    Direct computation shows that
    \[
        \Box(C-h^2)=2|\nabla h|^2,\qquad
        \langle\nabla|\nabla h|^2,\nabla h\rangle
                =2\langle\nabla^2h,dh\otimes dh\rangle.
    \]
    Consequently,
    \begin{align*}
        \Box w&=\frac{\Box|\nabla h|^2}{C-h^2}+\frac{2\langle
                \nabla|\nabla h|^2,\nabla(C-h^2)\rangle}{(C-h^2)^2}\\
        &\qquad-\frac{|\nabla h|^2\Box(C-h^2)}{(C-h^2)^2}
                -\frac{2|\nabla h|^2|\nabla(C-h^2)|^2}{(C-h^2)^3}\\
        &=-\frac{2|\nabla^2h|^2}{C-h^2}-\frac{8h\langle
                \nabla^2h,dh\otimes dh\rangle}{(C-h^2)^2}
                -2w^2-\frac{8h^2|\nabla h|^4}{(C-h^2)^3}\\
        &=-2w^2-\frac{2}{C-h^2}\left|\nabla^2h
                +\frac{2h}{C-h^2}dh\otimes dh\right|^2\\
        &\le-2w^2.
    \end{align*}
    By the maximum principle \eqref{eq:quadratic-maximum}, we obtain
    \[
        |\nabla h|^2\le
            \frac{C}{C-(\eta+\|\psi\|_\infty)^2}
                \|\nabla\psi\|_{\infty,0}^2.
    \]
    By letting $C\to+\infty$, we get \eqref{eq:weight-gradient}.

    By \eqref{eq:weight-gradient}, we can apply
            Proposition~\ref{prop:analytic-inputs}~\textup{(\romannumeral2)}
            to $\grad h$.
    The estimate \eqref{eq:weight-laplacian} therefore follows from
            \eqref{eq:divergence-bound}.

    Finally, let $c:=\eta+\|\psi\|_\infty$.
    Then both $h$ and $c-h$ are nonnegative solutions of the heat equation.
    By \eqref{eq:heat-pairing-monotonicity}, we have
    \[
        [h]_t\ge[h]_0\quad\text{and}\quad[c-h]_t\ge[c-h]_0
        \qquad\text{for}\quad0<t\le T.
    \]
    This proves \eqref{eq:weight-pairing} and completes the proof.
\end{proof}

\begin{lemma}
    \label{lem:ratio-energy}
    Let $\{\Omega_j\}$ be a smooth exhaustion of $M$ with
            $\supp\phi\subset\subset\Omega_1$, and let $u_j$ solve
            $\Box^*u_j=0$ on $\Omega_j\times[0,T]$, with zero
            boundary values and terminal value $\phi^2$.
    Extend $u_j$ by zero outside $\Omega_j$.
    If $M$ is compact, take $\Omega_j=M$ and $u_j=u$.
    Then $0\le u_j/u\le1$ and $u_j/u\to1$ pointwise on $M\times[0,T)$.
    Moreover, for $0\le s<t<T$, it holds that
    \begin{equation}
        \label{eq:ratio-energy}
        \int_s^t\int_{\Omega_j}u\left|\nabla\frac{u_j}{u}\right|^2
                \,d\mu_{g(\tau)}\,d\tau\to0.
    \end{equation}
\end{lemma}

\begin{proof}
    The first two assertions follow from the parabolic maximum principle
            and the convergence of the Dirichlet heat kernels to $K$.

    It remains to prove \eqref{eq:ratio-energy}.
    Since $\Box^*u=\Box^*u_j=0$, we have
    \[
        0=\Box^*(u\cdot\frac{u_j}{u})=-u\partial_t\frac{u_j}{u}
                -u\Delta\frac{u_j}{u}
                -2\langle\nabla u,\nabla\frac{u_j}{u}\rangle.
    \]
    Together with $\Box^*u=0$, it follows that
    \begin{align*}
        \partial_t\frac{u_j^2}{u}&=u\partial_t\left(\frac{u_j}{u}\right)^2
                +\frac{u_j^2}{u^2}\partial_t u\\
        &=-2\frac{u_j}{u}\left(u\Delta\frac{u_j}{u}
                +2\langle\nabla u,\nabla\frac{u_j}{u}\rangle\right)
                +\frac{u_j^2}{u^2}\left(-\Delta u+\mathcal R u\right)\\
        &=-\Delta\frac{u_j^2}{u}
                +2u\left|\nabla\frac{u_j}{u}\right|^2
                +\mathcal R\frac{u_j^2}{u}.
    \end{align*}
    Consequently,
    \begin{align*}
        \frac{d}{dt}\int_{\Omega_j}\frac{u_j^2}{u}\,d\mu
        &=\int_{\Omega_j}\left(\partial_t\frac{u_j^2}{u}
                -\mathcal R\frac{u_j^2}{u}\right)\,d\mu\\
        &=-\int_{\Omega_j}\Delta\frac{u_j^2}{u}\,d\mu
            +2\int_{\Omega_j}u\left|\nabla\frac{u_j}{u}\right|^2
                \,d\mu\\
        &=2\int_{\Omega_j}u\left|\nabla\frac{u_j}{u}\right|^2
                \,d\mu,
    \end{align*}
    where we used the divergence theorem and $u_j=0$ on $\partial\Omega_j$
            in the last step.
    Integrating over $(s,t)$ and letting $j\to\infty$,
            by monotone convergence and conservation of the mass of $u$,
            we obtain the required limit \eqref{eq:ratio-energy}.
\end{proof}

\subsection{Weighted Perelman energy}

We extend the vector field argument of
        \cite[Propositions~2.8 and~3.1--3.2]{HP2610b} to integrals weighted
        by positive solutions of the heat equation.
We first establish an integral inequality for evolving vector fields.
We then approximate $-\grad\log u$ on successive short time intervals
        to control the additional mixed term and obtain the weighted
        energy inequality.

Let $h$ be as in Lemma~\ref{lem:caloric-weights}.
For a smooth vector field $X$, define
\[
    E_X^h:=h\mathcal R_{g(t)}+2\diver_{g(t)}(hX)
            -h|X|_{g(t)}^2-2\Delta_{g(t)}h.
\]
Whenever $E_X^h(\cdot,t)\in L^1(M,u(t)\,d\mu_{g(t)})$, define
\[
    J_X^h(t):=[E_X^h]_t.
\]
This is a weighted analogue of $J_X$.
In particular, $J_X^1=J_X$.

\begin{proposition}
    \label{prop:weighted-vector}
    Let $X$ be a solution given by
            Proposition~\ref{prop:analytic-inputs}\,\textup{(\romannumeral2)},
            with initial value $X_s\in C_c^\infty(TM)$ at a time $s\in[0,T)$.
    Then $J_X^h(t)$ is well defined and finite for every $t\in[s,T)$.
    For any $s\le t_1<t_2<T$, both integrals below are finite,
            and it holds that
    \begin{equation}
        \label{eq:weighted-vector}
        \begin{split}
            &J_X^h(t_2)-J_X^h(t_1)\ge2\int_{t_1}^{t_2}
                    [h|\Ric+\nabla X|^2]_\tau\,d\tau\\
            &\qquad+4\int_{t_1}^{t_2}
                [\langle\Ric(\grad h)+\nabla_{\grad h}X,
                    X+\grad\log u\rangle]_\tau\,d\tau.
        \end{split}
    \end{equation}
\end{proposition}

\begin{proof}
    We first verify the required integrability.
    By \eqref{eq:divergence-bound} and Lemma~\ref{lem:caloric-weights},
            there exists a constant $\bar{C}>0$, which may depend on
            $K_*$, $h$, $X$ and the flow, but is independent of $(x,t)$,
            such that
    \[
        |E_X^h-h(\mathcal R+K_*)|\le\bar C(1+\sqrt{\mathcal R+K_*}).
    \]
    It follows that
    \begin{equation}
        \label{eq:weighted-vector-domination}
        -\bar C\le E_X^h\le\bar C(1+\mathcal R+K_*).
    \end{equation}
    Proposition~\ref{prop:analytic-inputs}\,(\romannumeral1) shows that
            $[|\mathcal R|]_t<+\infty$.
    Hence $J_X^h(t)$ is well defined and finite for every $t\in[s,T)$.
    By \eqref{eq:weight-bounds} and \eqref{eq:vector-F}, we have
    \begin{equation}
        \label{eq:weighted-vector-integral}
        \int_{t_1}^{t_2}[h|\Ric+\nabla X|^2]_\tau\,d\tau
                \le(\eta+\|\psi\|_\infty)\int_{t_1}^{t_2}
                [|\Ric+\nabla X|^2]_\tau\,d\tau<+\infty.
    \end{equation}
    By \eqref{eq:weight-gradient}, we have
    \begin{equation}
        \label{eq:weighted-vector-mixed}
        |\Ric(\grad h)+\nabla_{\grad h}X|\le|\nabla h|\,|\Ric+\nabla X|
            \le\|\nabla\psi\|_{\infty,0}|\Ric+\nabla X|.
    \end{equation}
    The second integral in \eqref{eq:weighted-vector} is finite by
            Cauchy-Schwarz, \eqref{eq:weighted-vector-integral} and the bounds
            for $X$ and $I$ in Proposition~\ref{prop:analytic-inputs} and
            \ref{prop:energy-entropy-inputs}.

    We next compute $\Box E_X^h$.
    By the contracted Bianchi identity, it holds that
    \[
        \diver(\Ric(\grad h))=\nabla_i(R^{ij}\nabla_jh)
                =\frac12\langle\nabla\mathcal R,\nabla h\rangle
                +R^{ij}\nabla_i\nabla_jh,
    \]
    and
    \begin{align*}
        g^{ij}\partial_t\Gamma_{ij}^k&=-g^{ij}g^{kl}
                (\nabla_iR_{jl}+\nabla_jR_{il}-\nabla_lR_{ij})
        =-2\nabla^iR_i{}^k+\nabla^k\mathcal R=0.
    \end{align*}
    Since $\Box h=0$, these identities imply
    \begin{equation}
        \label{eq:weighted-scalar-evolution}
            \begin{split}
            &\Box(h\mathcal R-2\Delta h)=h\Box\mathcal R
                    -2\langle\nabla h,\nabla\mathcal R\rangle
                    -2\partial_t\Delta h+2\Delta\partial_th\\
            &\qquad=2h|\Ric|^2-2\langle\nabla h,\nabla\mathcal R\rangle
                    -4R^{ij}\nabla_i\nabla_jh
                    +2g^{ij}(\partial_t\Gamma^k_{ij})\partial_kh\\
            &\qquad=2h|\Ric|^2-4\diver(\Ric(\grad h)).
        \end{split}
    \end{equation}
    Since both $\grad h$ and $X$ solve \eqref{eq:vector-heat}, we have
    \begin{align*}
        \Box\langle\grad h,X\rangle
                &=-2\Ric(\grad h,X)+\langle\Box\grad h,X\rangle\\
        &\qquad+\langle\grad h,\Box X\rangle
                -2\langle\nabla\grad h,\nabla X\rangle\\
        &=-2\langle\nabla\grad h,\nabla X\rangle.
    \end{align*}
    Direct computation shows that
    \begin{align*}
        \diver(\nabla_{\grad h}X)&=\nabla_i(\nabla^jh\nabla_jX^i)\\
        &=\nabla_i\nabla^jh\nabla_jX^i+\nabla^jh\nabla_j\nabla_iX^i
                +\nabla^jhR_{jk}X^k\\
        &=\langle\nabla\grad h,\nabla X\rangle
                +\langle\nabla h,\nabla\diver X\rangle
                +\Ric(\grad h,X).
    \end{align*}
    By the two identities above, $\Box h=0$ and \eqref{eq:Box-vector},
            we obtain
    \begin{equation}
        \label{eq:weighted-divergence-evolution}
        \begin{split}
            \Box\diver(hX)&=\Box(h\diver X)
                    +\Box\langle\grad h,X\rangle\\
            &=h\Box\diver X-2\langle\nabla h,\nabla\diver X\rangle
                    -2\langle\nabla\grad h,\nabla X\rangle\\
            &=2h\langle\Ric,\nabla X\rangle-2\diver(\nabla_{\grad h}X)
                    +2\Ric(\grad h,X).
        \end{split}
    \end{equation}
    By $\Box h=0$ and \eqref{eq:Box-vector} again, we have
    \begin{equation}
        \label{eq:weighted-norm-evolution}
        \begin{split}
            \Box(h|X|^2)&=h\Box|X|^2
                    -2\langle\nabla h,\nabla|X|^2\rangle\\
            &=-2h|\nabla X|^2-4\langle\nabla_{\grad h}X,X\rangle.
        \end{split}
    \end{equation}
    Combining \eqref{eq:weighted-scalar-evolution},
            \eqref{eq:weighted-divergence-evolution} and
            \eqref{eq:weighted-norm-evolution}, we arrive at
    \begin{equation}
        \label{eq:weighted-vector-local}
        \begin{split}
            \Box E_X^h&=2h|\Ric|^2-4\diver(\Ric(\grad h))
                    +4h\langle\Ric,\nabla X\rangle\\
                    &\qquad-4\diver(\nabla_{\grad h}X)+4\Ric(\grad h,X)\\
                    &\qquad+2h|\nabla X|^2+4\langle\nabla_{\grad h}X,X\rangle\\
            &=2h|\Ric+\nabla X|^2
                    +4\langle\Ric(\grad h)+\nabla_{\grad h}X,X\rangle\\
                    &\qquad-4\diver\bigl(\Ric(\grad h)
                    +\nabla_{\grad h}X\bigr).
        \end{split}
    \end{equation}

    Let $\Omega_j$ and $u_j$ be as in Lemma~\ref{lem:ratio-energy}.
    Denote by $V$ the unit outward normal to $\partial\Omega_j$ and
            by $d\sigma$ its induced boundary measure.
    Since $\Box^*u_j=0$, we have
    \begin{equation}
        \label{eq:weighted-vector-differential}
        \begin{split}
            &\frac{d}{dt}\int_{\Omega_j}E_X^hu_j\,d\mu
                    =\int_{\Omega_j}\bigl(u_j\partial_tE_X^h
                    +E_X^h(\partial_tu_j-\mathcal R u_j)\bigr)\,d\mu\\
            &\qquad=\int_{\Omega_j}\bigl(u_j\Box E_X^h+u_j\Delta E_X^h
                    -E_X^h\Delta u_j\bigr)\,d\mu\\
            &\qquad=2\int_{\Omega_j}h|\Ric+\nabla X|^2u_j\,d\mu
                    -\int_{\partial\Omega_j}E_X^h\partial_V u_j\,d\sigma\\
                    &\qquad\qquad+4\int_{\Omega_j}\langle\Ric(\grad h)
                    +\nabla_{\grad h}X,X+\grad\log u\rangle u_j\,d\mu\\
                    &\qquad\qquad+4\int_{\Omega_j}\langle\Ric(\grad h)
                    +\nabla_{\grad h}X,\grad\frac{u_j}{u}\rangle u\,d\mu\\
            &\qquad=:\mathbf{I}+\mathbf{II}+\mathbf{III}+\mathbf{IV},
        \end{split}
    \end{equation}
    where the third equality follows from \eqref{eq:weighted-vector-local},
            $u_j=0$ on $\partial\Omega_j$ and
            $\grad u_j=u_j\grad\log u+u\grad\frac{u_j}{u}$.

    Since $\partial_V u_j\le0$ on $\partial\Omega_j$,
            by \eqref {eq:weighted-vector-domination} and monotone convergence,
            together with the conservation of mass, we obtain
    \begin{align*}
        \int_{t_1}^{t_2}\mathbf{II}\,d\tau
                &\ge\bar C\int_{t_1}^{t_2}\int_{\partial\Omega_j}
                \partial_V u_j\,d\sigma\,d\tau
                =\bar C\int_{t_1}^{t_2}\int_{\Omega_j}\Delta u_j\,d\mu\,d\tau\\
        &=-\bar C\int_{t_1}^{t_2}\left(\frac{d}{d\tau}
                \int_{\Omega_j}u_j\,d\mu\right)\,d\tau\to0.
    \end{align*}

    By \eqref{eq:weight-gradient}, \eqref{eq:weighted-vector-mixed}
            and Cauchy-Schwarz, we obtain
    \begin{align*}
        \left|\int_{t_1}^{t_2}\mathbf{IV}\,d\tau\right|
                &\le4\|\nabla\psi\|_{\infty,0}\left(\int_{t_1}^{t_2}
                [|\Ric+\nabla X|^2]_\tau\,d\tau\right)^{1/2}\\
                &\qquad\times
                \left(\int_{t_1}^{t_2}\int_{\Omega_j}
                    u\left|\nabla\frac{u_j}{u}\right|^2
                    \,d\mu_{g(\tau)}\,d\tau\right)^{1/2}\to0,
    \end{align*}
    where the first time integral is finite by \eqref{eq:vector-F},
            and the second tends to zero by \eqref{eq:ratio-energy}
            in Lemma~\ref{lem:ratio-energy}.

    Finally, integrate \eqref{eq:weighted-vector-differential} over
            $(t_1,t_2)$ and let $j\to\infty$.
    Then \eqref{eq:weighted-vector} follows from the established
            estimates and dominated convergence.
    This completes the proof.
\end{proof}

For $h$ as in Lemma~\ref{lem:caloric-weights}, define the weighted energy
\[
    F^h(t):=[h(\mathcal R+|\nabla\log u|^2)]_t-2[\Delta h]_t,
    \qquad 0\le t<T,
\]
and set
\begin{equation}
    \label{eq:weighted-energy-terminal}
    \begin{split}
        F^h(T)&:=\int_Mh(T)
                \left(\mathcal R_{g(T)}\phi^2
                    +4|\nabla\phi|_{g(T)}^2\right)\,d\mu_{g(T)}\\
        &\qquad-2\int_M\phi^2\Delta_{g(T)}h(T)\,d\mu_{g(T)}.
    \end{split}
\end{equation}
In particular, $F^1=F$ on $[0,T]$.

\begin{proposition}
    \label{prop:weighted-energy}
    The function $F^h$ is finite and nondecreasing on $[0,T]$ and satisfies
    \begin{equation}
        \label{eq:weighted-energy-measure}
        dF^h\ge2[h|\Ric-\nabla\grad\log u|^2]_t\,dt
    \end{equation}
    as an inequality of measures on $(0,T)$.
    For almost every $t\in[0,T)$, we have $[|\Delta\log u|]_t<+\infty$ and
    \begin{equation}
        \label{eq:weighted-energy-laplacian}
        F^h(t)=[h(\mathcal R-2\Delta\log u-|\nabla\log u|^2)]_t.
    \end{equation}
\end{proposition}

Here $dF^h$ denotes the nonnegative Radon measure representing
        the distributional derivative of $F^h$ and $dt$ is Lebesgue measure.

\begin{proof}
    By Lemma~\ref{lem:caloric-weights}, there exists a constant
            $C(\eta,\psi)>0$ such that
    \begin{equation}
        \label{eq:weighted-energy-domination}
        h+\frac{|\nabla h|^2}{h}+\|\nabla\psi\|_{\infty,0}
                +\|\Delta_{g(0)}\psi\|_\infty\le C
                \quad\text{on}\quad M\times[0,T].
    \end{equation}
    Fix $t<T$.
    By Lemma~\ref{lem:caloric-weights} and Cauchy-Schwarz, we have
    \begin{equation}
        \label{eq:weighted-energy-laplacian-bound}
        [|\Delta h|]_t\le C(1+[\sqrt{\mathcal R+K_*}]_t)
                \le C(1+\sqrt{[\mathcal R]_t+K_*}).
    \end{equation}
    By Proposition~\ref{prop:analytic-inputs} and
            \ref{prop:energy-entropy-inputs}, we obtain
    \[
        |F^h(t)|\le C([|\mathcal R|]_t+I(t))
                +2[|\Delta h|]_t<+\infty.
    \]
    Since $\phi$ has compact support, we also have $|F^h(T)|<+\infty$
            and hence $F^h$ is well defined and finite on $[0,T]$.

    We now prove that, for $0\le s<t<T$,
    \begin{equation}
        \label{eq:weighted-energy}
        F^h(t)-F^h(s)
        \ge2\int_s^t[h|\Ric-\nabla\grad\log u|^2]_\tau\,d\tau.
    \end{equation}
    Let $X$ be as in Proposition~\ref{prop:weighted-vector}.
    For each $L>0$, choose a compactly supported Lipschitz cutoff
            $\varphi_L$ with $0\le\varphi_L\le1$,
            $|\nabla\varphi_L|\le2/L$ almost everywhere,
            and $\varphi_L\to1$ pointwise as $L\to+\infty$.
    Then
    \[
        [\varphi_L\diver(hX)]_t=-[\varphi_Lh\langle X,\grad\log u\rangle]_t
                -[h\langle\grad\varphi_L,X\rangle]_t.
    \]
    By \eqref{eq:divergence-bound} and Cauchy-Schwarz,
            $[|\diver X|]_t<+\infty$.
    Since $h$, $|\nabla h|_{g(t)}$ and $|X|_{g(t)}$ are bounded and
            $I(t)<+\infty$, letting $L\to+\infty$, by Cauchy-Schwarz and
            dominated convergence, we obtain
    \[
        [\diver(hX)]_t=-[h\langle X,\grad\log u\rangle]_t.
    \]
    Consequently,
    \begin{equation}
        \label{eq:weighted-score-gap}
        \begin{split}
            F^h(t)-J_X^h(t)
            &=[h|\nabla\log u|^2+h|X|^2-2\diver(hX)]_t\\
            &=[h|\nabla\log u|^2+h|X|^2+2h\langle X,\grad\log u\rangle]_t\\
            &=[h|X+\grad\log u|^2]_t.
        \end{split}
    \end{equation}

    Fix $0\le s<t<T$ and divide $[s,t]$ into $N$ equal subintervals,
            with endpoints
    \[
        t_i:=s+\frac{i}{N}(t-s),\qquad i=0,\ldots,N.
    \]
    Since $I(t_i)<+\infty$, we can choose $X_i\in C_c^\infty(TM)$ such that
    \begin{equation}
        \label{eq:partition-approximation}
        [|X_i+\grad\log u|^2]_{t_i}\le N^{-2}.
    \end{equation}
    Let $X_i$ evolve by \eqref{eq:vector-heat} in
            Proposition~\ref{prop:analytic-inputs}\,\textup{(\romannumeral2)}.
    We can apply \eqref{eq:weighted-vector} on each subinterval
            $[t_i,t_{i+1}]$.
    For any $0<\varepsilon<2$, by \eqref{eq:weighted-vector-mixed}
            and Young's inequality, we have
    \begin{align*}
        &\qquad\quad4|\langle\Ric(\grad h)+\nabla_{\grad h}X_i,
                X_i+\grad\log u\rangle|\\
        &\qquad\le\varepsilon h|\Ric+\nabla X_i|^2
                +\frac4\varepsilon\frac{|\nabla h|^2}{h}
                    |X_i+\grad\log u|^2\\
        &\qquad\le\varepsilon h|\Ric+\nabla X_i|^2
                +\frac{4C}{\varepsilon}|X_i+\grad\log u|^2.
    \end{align*}
    By \eqref{eq:weighted-score-gap}, \eqref{eq:weighted-vector}
            and \eqref{eq:partition-approximation}, we obtain
    \begin{equation}
        \label{eq:weighted-partition}
        \begin{split}
            F^h(t_{i+1})-F^h(t_i)&=J_{X_i}^h(t_{i+1})-J_{X_i}^h(t_i)
                    +[h|X_i+\grad\log u|^2]_{t_{i+1}}\\
                    &\qquad-[h|X_i+\grad\log u|^2]_{t_i}\\
            &\ge(2-\varepsilon)\int_{t_i}^{t_{i+1}}
                    [h|\Ric+\nabla X_i|^2]_\tau\,d\tau\\
                    &\qquad-\frac{4C}{\varepsilon}\int_{t_i}^{t_{i+1}}
                    [|X_i+\grad\log u|^2]_\tau\,d\tau-\frac C{N^2}.
        \end{split}
    \end{equation}
    By \eqref{eq:score-gap}, \eqref{eq:vector-F}, the monotonicity of $F$
            and \eqref{eq:partition-approximation},
            we have for $t_i\le\tau\le t_{i+1}$,
    \begin{align*}
        [|X_i+\grad\log u|^2]_\tau
        &=F(\tau)-J_{X_i}(\tau)\\
        &\le F(t_{i+1})-J_{X_i}(t_i)\\
        &\le F(t_{i+1})-F(t_i)+N^{-2}.
    \end{align*}
    Define a vector field $X^{(N)}$ on $[s,t)$ by setting $X^{(N)}:=X_i$
            on $[t_i,t_{i+1})$.
    Then
    \begin{equation}
        \label{eq:partition-score}
        \begin{split}
            \int_s^t[|X^{(N)}+\grad\log u|^2]_\tau\,d\tau
                    \le\frac{t-s}{N}\left(F(t)-F(s)+\frac1N\right)\to0.
        \end{split}
    \end{equation}
    Combining with \eqref{eq:weighted-partition}, we obtain
    \begin{equation}
        \label{eq:weighted-partition-bound}
        \begin{split}
            F^h(t)-F^h(s)
            &\ge(2-\varepsilon)\int_s^t
                    [h|\Ric+\nabla X^{(N)}|^2]_\tau\,d\tau\\
            &\qquad-\frac{4C(t-s)}{N\varepsilon}
                    \left(F(t)-F(s)+\frac1N\right)-\frac CN.
        \end{split}
    \end{equation}

    To prove \eqref{eq:weighted-energy}, it suffices to show that
    \begin{equation}
        \label{eq:weighted-energy-liminf}
        \int_s^t[h|\Ric-\nabla\grad\log u|^2]_\tau\,d\tau
        \le\liminf_{N\to\infty}
                \int_s^t[h|\Ric+\nabla X^{(N)}|^2]_\tau\,d\tau.
    \end{equation}
    Indeed, assuming \eqref{eq:weighted-energy-liminf}, we can take
            $N\to\infty$ in \eqref{eq:weighted-partition-bound} and then let
            $\varepsilon\to0^+$ to obtain \eqref{eq:weighted-energy}.

    Write $Y:=-\grad\log u$ for brevity.
    Fix $L>0$ and use the cutoff $\varphi_L$ chosen above.
    Since $\varphi_L$ has compact support, there exists a constant $\bar C>0$
            independent of $N$ such that
    \begin{align*}
        &\int_s^t\bigl[\varphi_L h\bigl(|\Ric+\nabla Y|^2
                -|\Ric+\nabla X^{(N)}|^2\bigr)\bigr]_\tau\,d\tau\\
        &\qquad=-\int_s^t\big[\varphi_L h|\nabla X^{(N)}
                -\nabla Y|^2\big]_\tau\,d\tau\\
                &\qquad\qquad-2\int_s^t\int_M\varphi_L hu\langle
                \Ric+\nabla Y,\nabla X^{(N)}-\nabla Y
                \rangle\,d\mu_{g(\tau)}\,d\tau\\
        &\qquad\le2\int_s^t\int_M
                \bigl\langle\diver\bigl(\varphi_L hu(\Ric+\nabla Y)\bigr),
                X^{(N)}-Y\bigr\rangle
                \,d\mu_{g(\tau)}\,d\tau\\
        &\qquad\le\bar C\int_s^t[|X^{(N)}-Y|]_\tau\,d\tau\to0,
    \end{align*}
    where we used $\langle\alpha,\nabla Z\rangle=\diver((\alpha)^*Z)
            -\langle\diver(\alpha),Z\rangle$ for $(1,1)$-tensor $\alpha$
            and vector field $Z$ and the compact support of $\varphi_L$
            in the second step, and Cauchy-Schwarz and
            \eqref{eq:partition-score} in the last step.
    By letting $L\to+\infty$ and using Fatou's lemma, we obtain
            \eqref{eq:weighted-energy-liminf}.
    This proves \eqref{eq:weighted-energy} for all $0\le s<t<T$.
    Consequently, $F^h$ is nondecreasing on $[0,T)$ and
            \eqref{eq:weighted-energy-measure} holds on $(0,T)$.

    We next prove \eqref{eq:weighted-energy-laplacian}.
    Since $h\ge\eta$, by \eqref{eq:weighted-energy},
            the finiteness of $F^h$ and
            Proposition~\ref{prop:analytic-inputs}\,\textup{(\romannumeral1)},
            we have
    \begin{align*}
        \int_s^t[|\nabla\grad\log u|^2]_\tau\,d\tau
        &\le\frac2\eta\int_s^t[h|\Ric-\nabla\grad\log u|^2]_\tau\,d\tau\\
        &\qquad+2\int_s^t[|\Ric|^2]_\tau\,d\tau<+\infty.
    \end{align*}
    Since $[s,t]\subset[0,T)$ is arbitrary, we have
            for almost every $\tau\in[0,T)$,
    \[
        [|\Delta\log u|]_\tau=[|\tr\nabla\grad\log u|]_\tau
        \le\sqrt{n[|\nabla\grad\log u|^2]_\tau}<+\infty.
    \]
    Fix such a time $\tau$.
    Then
    \[
        h(\mathcal R-2\Delta\log u-|\nabla\log u|^2)
                \in L^1(M,u(\tau)\,d\mu_{g(\tau)}).
    \]
    Fix $L>0$ and choose $\varphi_L$ as above with respect to $g(\tau)$.
    Then
    \begin{align*}
        [\varphi_L\Delta h]_\tau
        &=-[\varphi_L\langle\nabla h,\nabla\log u\rangle]_\tau
                -[\langle\nabla\varphi_L,\nabla h\rangle]_\tau,\\
        [\varphi_Lh\Delta\log u]_\tau
        &=-[\varphi_Lh|\nabla\log u|^2]_\tau
                -[\varphi_L\langle\nabla h,\nabla\log u\rangle]_\tau\\
        &\qquad-[h\langle\nabla\varphi_L,\nabla\log u\rangle]_\tau.
    \end{align*}
    By Lemma~\ref{lem:caloric-weights}, Cauchy-Schwarz, $I(\tau)<+\infty$
            and the integrability already established, we can let $L\to+\infty$
            and use dominated convergence to obtain
    \begin{align*}
        [\Delta h]_\tau&=-[\langle\nabla h,\nabla\log u\rangle]_\tau,\\
        [h\Delta\log u]_\tau&=-[h|\nabla\log u|^2]_\tau
                -[\langle\nabla h,\nabla\log u\rangle]_\tau.
    \end{align*}
    Thus, \eqref{eq:weighted-energy-laplacian} follows from the definition
            of $F^h(\tau)$ and the two identities above.

    It remains to extend the monotonicity of $F^h$ to $t=T$.
    We prove that
    \begin{equation}
        \label{eq:weighted-energy-terminal-continuity}
        \lim_{t\to T^-}F^h(t)=F^h(T).
    \end{equation}
    By Propositions~\ref{prop:analytic-inputs}\,\textup{(i)} and
            \ref{prop:energy-entropy-inputs}\,\textup{(i)}, we have
    \[
        I(t)\to I(T),\qquad [\mathcal R]_t\to[\mathcal R]_T
        \qquad\text{as}\quad t\to T^-.
    \]
    Recall that $C\ge h$ in \eqref{eq:weighted-energy-domination}.
    Following the argument for $\lim\limits_{t\to T^-}F(t)=F(T)$
            in the proof of \cite[Proposition~3.1]{HP2610b}, we write
            the integrals with respect to $d\mu_{g(T)}$ and use local smooth
            convergence and Fatou's lemma to obtain
    \begin{align*}
        \liminf_{t\to T^-}[h|\nabla\log u|^2]_t
                &\ge4\int_Mh(T)|\nabla\phi|_{g(T)}^2\,d\mu_{g(T)},\\
        \liminf_{t\to T^-}[(C-h)|\nabla\log u|^2]_t
                &\ge4\int_M(C-h(T))|\nabla\phi|_{g(T)}^2\,d\mu_{g(T)}.
    \end{align*}
    Since $\lim\limits_{t\to T^-}I(t)=I(T)$, the two inequalities above
            imply that
    \begin{equation}
        \label{eq:weighted-fisher-terminal}
        [h|\nabla\log u|^2]_t\to4\int_Mh(T)|\nabla\phi|_{g(T)}^2\,d\mu_{g(T)}.
    \end{equation}
    The same argument applied to the nonnegative function
            $(\mathcal R+K_*)u$ shows that
    \[
        [h(\mathcal R+K_*)]_t\to[h(\mathcal R+K_*)]_T.
    \]
    Since $[h]_t=[h]_T$ by \eqref{eq:weight-pairing}, it follows that
    \begin{equation}
        \label{eq:weighted-scalar-terminal}
        [h\mathcal R]_t\to[h\mathcal R]_T.
    \end{equation}
    Moreover, since $\grad h$ solves \eqref{eq:vector-heat} with initial value
            $\grad_{g(0)}\psi\in C_c^\infty(TM)$, by
            Proposition~\ref{prop:analytic-inputs}\,\textup{(\romannumeral2)},
            $t\to[\Delta h]_t$ is absolutely continuous on $[0,T]$.
    In particular,
    \begin{equation}
        \label{eq:weighted-laplacian-terminal}
        [\Delta h]_t\to
                \int_M\phi^2\Delta_{g(T)}h(T)\,d\mu_{g(T)}.
    \end{equation}
    Then \eqref{eq:weighted-energy-terminal-continuity} follows from
            \eqref{eq:weighted-fisher-terminal},
            \eqref{eq:weighted-scalar-terminal} and
            \eqref{eq:weighted-laplacian-terminal}.

    For fixed $0\le s<T$, letting $t\to T^-$ in \eqref{eq:weighted-energy},
            by \eqref{eq:weighted-energy-terminal-continuity}
            and monotone convergence, we obtain
            \eqref{eq:weighted-energy} also for $t=T$.
    Thus $F^h$ is nondecreasing on $[0,T]$.
\end{proof}

\subsection{Weighted Boltzmann-Shannon entropy}

Let $h$ be as in Lemma~\ref{lem:caloric-weights}.
By Proposition~\ref{prop:energy-entropy-inputs}\,\textup{(\romannumeral2)}
        and the boundedness of $h$, we have
        $h(t)u(t)\log u(t)\in L^1(M,d\mu_{g(t)})$ for every $t\in[0,T]$.
We therefore define
\[
    H^h(t):=-\int_Mh(t)u(t)\log u(t)\,d\mu_{g(t)},
    \qquad 0\le t\le T.
\]
In particular, $H^1=H$ and
\[
    H^h(T)=-\int_Mh(T)\phi^2\log\phi^2\,d\mu_{g(T)}.
\]
We extend \eqref{eq:unweighted-entropy} by the regularization argument
        in the proof of \cite[Proposition~3.4]{HP2610b}.
Using the heat equation for $h$, we write the terms involving
        derivatives of $h$ as a divergence whose integral vanishes.

\begin{proposition}
    \label{prop:weighted-H}
    The function $H^h$ is absolutely continuous on $[0,T]$ and satisfies
    \begin{equation}
        \label{eq:weighted-entropy}
        H^h(t)-H^h(s)
            =-\int_s^t[h(\mathcal R+|\nabla\log u|^2)]_\tau\,d\tau
            \quad\text{for}\quad0\le s<t\le T.
    \end{equation}
\end{proposition}

\begin{proof}
    Let $U$ be the constant upper bound of $u$ in \eqref{eq:conjugate-upper}.
    For any $\varepsilon>0$, let
    \[
        v_\varepsilon:=\log\frac{U+\varepsilon}{u+\varepsilon}\ge0.
    \]
    Then $v_\varepsilon$ is bounded and smooth on $M\times[0,T]$.
    Whenever $u>0$, $v_\varepsilon$ increases to $\log(U/u)$
            as $\varepsilon\to0^+$.

    For $\tau<T$, since $\Box^*u=0$, we have
    \[
        \nabla v_\varepsilon=-\frac{u}{u+\varepsilon}\nabla\log u,\qquad
        \partial_\tau v_\varepsilon+\Delta v_\varepsilon
                =-\frac{u}{u+\varepsilon}\mathcal R
                +\frac{|\nabla u|^2}{(u+\varepsilon)^2}.
    \]
    Recalling $\Box h=0$, we have
    \begin{equation}
        \label{eq:weighted-entropy-regularization}
        \begin{split}
            &\quad\qquad\partial_\tau(hv_\varepsilon)+\Delta(hv_\varepsilon)
                    +2\langle\nabla\log u,\nabla(hv_\varepsilon)\rangle\\
            &\qquad=h\bigl(\partial_\tau v_\varepsilon+\Delta v_\varepsilon
                    +2\langle\nabla\log u,\nabla v_\varepsilon\rangle\bigr)\\
                    &\qquad\qquad+2v_\varepsilon\Delta h+2\langle\nabla h,
                    \nabla v_\varepsilon+v_\varepsilon\nabla\log u\rangle\\
            &\qquad=-\frac{hu(u+2\varepsilon)}{(u+\varepsilon)^2}
                    |\nabla\log u|^2-\frac{hu}{u+\varepsilon}\mathcal R
                    +\frac{2\diver(uv_\varepsilon\grad h)}{u}.
        \end{split}
    \end{equation}

    To verify the integrability required by \eqref{eq:chain-pairing}, we only
            need to check the last term on the right above, since
    \[
        0\le\frac{u(u+2\varepsilon)}{(u+\varepsilon)^2}\le1,
        \qquad 0\le\frac{u}{u+\varepsilon}\le1,
    \]
    and $h$, $I(\tau)$ and $[|\mathcal R|]_\tau$ are uniformly bounded.
    By expanding $\diver(uv_\varepsilon\grad h)$ and using Cauchy-Schwarz
            and $|\nabla v_\varepsilon|\le|\nabla\log u|$, we obtain
    \[
            \int_M|\diver(uv_\varepsilon\grad h)|\,d\mu_{g(\tau)}
            \le\|v_\varepsilon\|_\infty[|\Delta h|]_\tau
            +(\|v_\varepsilon\|_\infty+1)
                    \|\nabla\psi\|_{\infty,0}I(\tau)^{1/2}.
    \]
    The right-hand side is uniformly bounded by the bound for
            $[|\Delta h|]_\tau$ in \eqref{eq:weighted-energy-laplacian-bound}
            and the bound for $I$ in
            Proposition~\ref{prop:energy-entropy-inputs}
            \textup{(\romannumeral1)}.

    For each $L>0$, as in the proof of Proposition~\ref{prop:weighted-energy},
            choose a compactly supported Lipschitz cutoff
            $\varphi_L$ with $0\le\varphi_L\le1$,
            $|\nabla\varphi_L|\le2/L$ almost everywhere,
            and $\varphi_L\to1$ pointwise as $L\to+\infty$.
    Then
    \begin{align*}
        \left|\int_M\varphi_L\diver(uv_\varepsilon\grad h)
                \,d\mu_{g(\tau)}\right|
        &=\left|\int_Muv_\varepsilon\langle\nabla\varphi_L,\nabla h\rangle
                \,d\mu_{g(\tau)}\right|\\
        &\le\frac2L\|v_\varepsilon\|_\infty\|\nabla\psi\|_{\infty,0}\to0.
    \end{align*}
    By applying \eqref{eq:chain-pairing} to $hv_\varepsilon$ and using
            \eqref{eq:weighted-entropy-regularization}, we obtain
    \[
        [hv_\varepsilon]_t-[hv_\varepsilon]_s
        =-\int_s^t\left[\frac{hu(u+2\varepsilon)}{(u+\varepsilon)^2}
                |\nabla\log u|^2+\frac{hu}{u+\varepsilon}\mathcal R
                \right]_\tau\,d\tau.
    \]
    Letting $\varepsilon\to0^+$, by dominated convergence, together with
            $[h]_t=[h]_s$ in \eqref{eq:weight-pairing}, we obtain
            \eqref{eq:weighted-entropy}.
    The absolute continuity of $H^h$ follows from the uniform bound
            for the integrand.
\end{proof}

By the definition of $F^h$, the identity above can also be written as
\[
    H^h(t)-H^h(s)
        =-\int_s^t\bigl(F^h(\tau)+2[\Delta h]_\tau\bigr)\,d\tau.
\]
For $h=1$, this is the identity \eqref{eq:unweighted-entropy}.

\subsection{Weighted \texorpdfstring{$\mathcal W$}{W}-entropy}

We combine the weighted energy inequality and entropy identity to prove
        monotonicity of the weighted $\mathcal W$-entropy defined below,
        following \cite[Section~3.3]{HP2610b}.
This monotonicity will be used in the next subsection to prove
        a differential Harnack inequality for local entropy minimizers.

Fix $\tau>0$ and let $h$ be as in Lemma~\ref{lem:caloric-weights}.
Since $F^h$, $H^h$ and $[h]_t$ are finite on $[0,T]$, we define
\begin{equation}
    \label{eq:weighted-W}
    \begin{split}
        \mathcal W^h(t)&:=(\tau+T-t)F^h(t)+H^h(t)\\
                &\qquad-\left(n+\frac n2\log(4\pi(\tau+T-t))\right)[h]_t.
    \end{split}
\end{equation}
By the definition of $F^h$ and $H^h$, we have
\begin{equation}
    \label{eq:weighted-W-terminal}
    \begin{split}
        \mathcal W^h(T)
        &=\tau\int_Mh(T)\left(\mathcal R_{g(T)}\phi^2
                +4|\nabla\phi|_{g(T)}^2\right)\,d\mu_{g(T)}\\
        &\qquad-2\tau\int_M\phi^2\Delta_{g(T)}h(T)\,d\mu_{g(T)}
            -\int_Mh(T)\phi^2\log\phi^2\,d\mu_{g(T)}\\
        &\qquad-\left(n+\frac n2\log(4\pi\tau)\right)
                \int_Mh(T)\phi^2\,d\mu_{g(T)}.
    \end{split}
\end{equation}

\begin{proposition}
    \label{prop:weighted-W}
    The function $\mathcal W^h$ is nondecreasing on $[0,T]$.
\end{proposition}

\begin{proof}
    By Propositions~\ref{prop:weighted-energy}
            and~\ref{prop:weighted-H}, $F^h$ is bounded and
            nondecreasing on $[0,T]$, and $H^h$ is absolutely
            continuous on $[0,T]$.
    By \eqref{eq:weighted-entropy}, \eqref{eq:weight-pairing},
            \eqref{eq:weighted-energy-measure} and
            \eqref{eq:weighted-energy-laplacian}, we obtain
    \begin{equation}
        \label{eq:d-weighted-W}
        \begin{aligned}
        d\mathcal W^h&=(\tau+T-t)\,dF^h-F^h(t)\,dt
                -[h(\mathcal R+|\nabla\log u|^2)]_t\,dt\\
                &\qquad+\frac{n}{2(\tau+T-t)}[h]_t\,dt\\
        &\ge2(\tau+T-t)[h|\Ric-\nabla\grad\log u|^2]_t\,dt
                -2[h(\mathcal R-\Delta\log u)]_t\,dt\\
                &\qquad+\frac{n}{2(\tau+T-t)}[h]_t\,dt\\
        &=2(\tau+T-t)\left[h\left|\Ric-\nabla\grad\log u
                    -\frac{\operatorname{Id}}{2(\tau+T-t)}
                    \right|^2\right]_t\,dt\ge0.
        \end{aligned}
    \end{equation}
    This is the weighted form of Perelman's monotonicity
            \cite[(3.4) and Proposition~9.1]{Perelman0211}.
    The one-sided limits of $\mathcal W^h$ exist because $F^h$ is
            bounded and monotone and $H^h$ is continuous.
    Then for any $0\le s<t\le T$, we have
    \[
        \mathcal W^h(s)\le\mathcal W^h(s^+)
                \le\mathcal W^h(t^-)\le\mathcal W^h(t).
    \]
    This completes the proof.
\end{proof}

\subsection{A differential Harnack inequality for local entropy minimizers}

We use the monotonicity of $\mathcal W^h$ and the Euler-Lagrange equation
        for a local entropy minimizer to prove Wang's differential
        Harnack inequality \cite[Theorem~4.2]{Wang18CambJ}
        under the hypotheses of this section.
The corresponding inequality for the conjugate heat kernel is due to
        Perelman \cite[Corollary~9.3]{Perelman0211}.

\begin{theorem}
    \label{thm:local-harnack}
    Let $\Omega\subset\subset M$ be a smooth domain, let $\tau>0$,
            and let $\phi$ be a minimizer for $\mu(\Omega,g(T),\tau)$.
    Extend $\phi$ by zero outside $\Omega$, and define $u$ by
            \eqref{eq:conjugate-density} with terminal value $\phi^2$.
    Write $\mu:=\mu(\Omega,g(T),\tau)$ and consider
    \begin{align*}
        v:=\biggl\{&(\tau+T-t)(\mathcal R-2\Delta\log u-|\nabla\log u|^2)\\
                &-\log u-\frac n2\log(4\pi(\tau+T-t))-n-\mu\biggr\}u.
    \end{align*}
    Then
    \begin{equation}
        \label{eq:harnack-density}
        v\le0\quad\text{on }M\times[0,T).
    \end{equation}
\end{theorem}

\begin{proof}
    Fix $s\in[0,T)$ and a nonnegative $\psi\in C_c^\infty(M)$.
    For smooth approximations $\phi_j$ of $\phi$, we will use
            Proposition~\ref{prop:weighted-W} and the conservation
            identity \eqref{eq:weight-pairing} to prove
            \eqref{eq:harnack-test}.
    By the Euler-Lagrange equation \eqref{eq:local-minimizer} for $\phi$,
            the right-hand side of \eqref{eq:harnack-test} tends to zero
            as $j\to\infty$.

    To use Proposition~\ref{prop:weighted-W}, we first approximate
            $\phi$ by smooth compactly supported functions.
    By the regularity recalled in Section~\ref{sec:local-entropy},
            $\phi$ is smooth in $\Omega$ and belongs to
            $C^{2,\beta}(\overline\Omega)$ for any $0<\beta<1$.
    If $\partial\Omega=\varnothing$, take $\phi_j=\phi$.
    Otherwise, there exists a constant $C>0$ such that
            $|\nabla\phi|_{g(T)}\le C$.
    Since $\phi=0$ on $\partial\Omega$, we have
            $\phi\le C d_{g(T)}(\cdot,\partial\Omega)$.
    For sufficiently large $j$, choose smooth cutoffs $\varphi_j$
            which vanish where
            $d_{g(T)}(\cdot,\partial\Omega)\le j^{-1}$, equal one where
            $d_{g(T)}(\cdot,\partial\Omega)\ge2j^{-1}$, and satisfy
            $0\le\varphi_j\le1$ and $|\nabla\varphi_j|_{g(T)}\le2j$.
    Then
    \[
        \phi_j:=\frac{\varphi_j\phi}
                {\|\varphi_j\phi\|_{L^2(\Omega,g(T))}}
                \in\mathscr S(\Omega,g(T))
    \]
    converges to $\phi$ uniformly and strongly in $W^{1,2}(\Omega,g(T))$.
    Indeed, $|(1-\varphi_j)\phi|\le Cj^{-1}$, and the gradient terms
            $(1-\varphi_j)|\nabla\phi|_{g(T)}$ and
            $\phi|\nabla\varphi_j|_{g(T)}$ are uniformly bounded
            and supported in
            $\{x\in\overline\Omega\mid d_{g(T)}(x,\partial\Omega)\le2j^{-1}\}$,
            whose volume tends to zero.
    The normalizing factors tend to one.
    We also have $\phi_j^2\log\phi_j^2\to\phi^2\log\phi^2$ uniformly
            on $\overline\Omega$.

    Let $u_j$ be given by \eqref{eq:conjugate-density} with terminal
            value $\phi_j^2$, and let $v_j$ be the expression defining
            $v$ with $u_j$ in place of $u$.
    Since $\supp\phi_j\subset\overline\Omega=\supp\phi$, we have
            $u_j\to u$ locally smoothly on $M\times[0,T)$
            and hence $v_j\to v$ locally smoothly on $M\times[0,T)$.
    Fix $\eta>0$ and let $h$ be defined as in Lemma~\ref{lem:caloric-weights},
            with initial time $s$ and initial value $h(s)=\eta+\psi$.
    Write $\mathcal W_j^h$ for the weighted entropy defined in
            \eqref{eq:weighted-W} with respect to $u_j$ and the weight $h$,
            and write $\mathcal W_j=\mathcal W_j^1$ for the unweighted entropy.
    By the definition of $\mathcal W_j^h$ and $v_j$, we have
    \begin{equation}
        \begin{split}
            &\mathcal W_j^h(s)-\eta\mathcal W_j(s)=(\tau+T-s)
                    \int_M\psi(\mathcal R+|\nabla\log u_j|^2)u_j\,d\mu_{g(s)}\\
            &\qquad\qquad-2(\tau+T-s)\int_Mu_j\Delta\psi\,d\mu_{g(s)}
                    -\int_M\psi u_j\log u_j\,d\mu_{g(s)}\\
            &\qquad\qquad-\left(n+\frac n2\log(4\pi(\tau+T-s))\right)
                    \int_M\psi u_j\,d\mu_{g(s)}\\
            &\quad\qquad\qquad\qquad=\int_M\psi v_j(s)\,d\mu_{g(s)}
                    +\mu\int_M\psi u_j(s)\,d\mu_{g(s)},
        \end{split}
    \end{equation}
    where we used the following identity in the last step:
    \[
        \int_Mu_j\Delta\psi\,d\mu_{g(s)}=\int_M\psi\Delta u_j\,d\mu_{g(s)}
                =\int_M\psi u_j\bigl(\Delta\log u_j+|\nabla\log u_j|^2\bigr)
                \,d\mu_{g(s)}.
    \]
    By Proposition~\ref{prop:weighted-W} and \eqref{eq:weight-pairing}
            in Lemma~\ref{lem:caloric-weights}, it follows that
    \begin{equation}
        \label{eq:harnack-test}
        \begin{split}
            &\quad\qquad\int_M\psi v_j(s)\,d\mu_{g(s)}
                    +\eta\bigl(\mathcal W_j(s)-\mu\bigr)\\
            &\qquad=\mathcal W_j^h(s)-\mu\int_M(\eta+\psi)u_j(s)\,d\mu_{g(s)}\\
            &\qquad\le\mathcal W_j^h(T)
                    -\mu\int_Mh(T)\phi_j^2\,d\mu_{g(T)}.
        \end{split}
    \end{equation}

    By the uniform convergence of $\phi_j$ on $\overline\Omega$ and its
            strong convergence in $W^{1,2}(\Omega,g(T))$,
            every term of $\mathcal W_j^h(T)$ converges.
    By the Euler-Lagrange equation \eqref{eq:local-minimizer}, we have
    \begin{equation}
        \begin{split}
            &\quad\qquad\lim_{j\to\infty}\left(\mathcal W_j^h(T)
                    -\mu\int_Mh(T)\phi_j^2\,d\mu_{g(T)}\right)\\
            &\qquad=2\tau\int_\Omega\big(2h|\nabla\phi|^2+2h\phi\Delta\phi
                    -\phi^2\Delta h\big)\,d\mu_{g(T)}=0,\\
        \end{split}
    \end{equation}
    where we used Green's formula and $\phi=0$ on $\partial\Omega$
            in the last step.
    Since $\phi_j$ is uniformly bounded, by \eqref{eq:conjugate-upper}, there
            exists $\bar U\ge1$ such that $u_j\le\bar U$
            on $M\times[0,T]$ for all $j$.
    Then
    \begin{align*}
        \mathcal W_j(s)-\mu&\ge-K_*(\tau+T-s)-\log\bar U
                -n-\frac n2\log(4\pi(\tau+T-s))-\mu\ge-C,
    \end{align*}
    for some $C>0$ independent of $j$ and $\eta$.
    Consequently, letting $j\to\infty$ in \eqref{eq:harnack-test}, followed by
            $\eta\to0^+$, we obtain
    \[
        \int_M\psi v(s)\,d\mu_{g(s)}\le0.
    \]
    Since $\psi$ and $s$ are arbitrary, this completes the proof.
\end{proof}

\begin{remark}
    Since $u>0$ for $t<T$, we may divide \eqref{eq:harnack-density}
            by $u$ to obtain
    \begin{equation}
        \label{eq:local-harnack}
        \begin{split}
            &(\tau+T-t)\bigl(\mathcal R_{g(t)}
                -2\Delta_{g(t)}\log u-|\nabla\log u|_{g(t)}^2\bigr)\\
            &\qquad\qquad-\log u-\frac n2\log(4\pi(\tau+T-t))-n\\
            &\qquad\le\mu(\Omega,g(T),\tau)
                \quad\text{on}\quad M\times[0,T).
        \end{split}
    \end{equation}
    Perelman \cite[Section~9]{Perelman0211} and Wang
            \cite[Theorem~4.2]{Wang18CambJ} use the function $f$ defined by
    \begin{align*}
        f&=-\log u-\frac n2\log(4\pi(\tau+T-t)),\\
        u&=(4\pi(\tau+T-t))^{-n/2}e^{-f}.
    \end{align*}
    With this notation, \eqref{eq:local-harnack} becomes
    \[
        (\tau+T-t)(2\Delta f-|\nabla f|^2+\mathcal R)+f-n
                \le\mu(\Omega,g(T),\tau),
    \]
    and the tensor in \eqref{eq:d-weighted-W} is
            $\Ric+\nabla\grad f-\operatorname{Id}/(2(\tau+T-t))$.
\end{remark}

\section{Local entropy and pseudolocality}
\label{sec:local-pseudolocality}

We prove Theorem~\ref{thm:local-pseudolocality} by adapting Wang's
        local entropy argument \cite[Sections~3--4]{Wang2010}.
In the first four subsections, we assume that
\[
    \mathcal R_{g(t)}\ge-K_*\quad\text{on}\quad M\times[0,T]
            \quad\text{for some}\quad K_*\ge0.
\]
Under this assumption, we combine Theorem~\ref{thm:local-harnack}
        with a distance cutoff to prove the almost
        monotonicity of local entropy in
        Lemma~\ref{lem:local-entropy-transport}, with an error independent
        of the scalar curvature lower bound.

The subsequent entropy gap and curvature estimates follow Wang's
        geometric argument.
Since the original flows need not have globally bounded curvature,
        we use local curvature bounds in the compactness and
        point-picking arguments.
In Lemma~\ref{lem:local-entropy-gap}, the curvature bounds on balls whose
        radii tend to infinity yield a complete limit with globally bounded
        curvature, so we can use Wang's entropy rigidity theorem.
By these arguments, we obtain
        Proposition~\ref{prop:scalar-bounded-pseudolocality}
        with constants independent of the scalar curvature lower bound.

In the last subsection, we remove this assumption by shifting the
        initial time to $\varepsilon>0$ and using the scalar curvature
        lower bound $\mathcal R_{g(t)}\ge-n/(2\varepsilon)$ for
        $\varepsilon\le t\le T$ from \eqref{eq:scalar-lower-bound-2}.
Lemma~\ref{lem:local-entropy-metric-comparison} verifies the initial
        entropy hypothesis for the shifted flow uniformly over
        all relevant scales, including scales tending to zero.
We then apply Proposition~\ref{prop:scalar-bounded-pseudolocality}
        and let $\varepsilon\to0$ to prove the main theorem.

\subsection{Almost monotonicity of local entropy}

The following lemma extends Wang's almost monotonicity for
        local entropy \cite[Theorem~2.10]{Wang2010} to complete flows
        with scalar curvature bounded below.
As in \cite[Theorems~5.1 and~5.4]{Wang18CambJ}, we cut off the square
        root of a conjugate heat solution at the initial time and normalize
        it in $L^2$ to obtain a test function.
The differential Harnack inequality \eqref{eq:local-harnack}
        bounds its $\mathcal W$-value in terms of the terminal local entropy
        and the cutoff error.
We then control this error by estimating the mass from the cutoff.

\begin{lemma}
    \label{lem:local-entropy-transport}
    There is a universal constant $C_0>0$ with the following property.
    Let $(M^n,g(t))$, $t\in[0,T]$, be a complete Ricci flow with
            $\mathcal R_{g(t)}\ge-K_*$ for some $K_*\ge0$, and let $p\in M$.
    Suppose that $A\ge1000n$ and
    \begin{equation}
        \label{eq:central-ricci-bound}
        \Ric_{g(t)}\le\frac{(n-1)A}{100nt}
            \quad\text{on } B_{g(t)}(p,\sqrt t)
            \quad\text{for all } 0<t\le T.
    \end{equation}
    Then for every $0<\tau\le A^2T$, we have
    \begin{equation}
        \label{eq:local-entropy-transport}
        \mu\bigl(B_{g(T)}(p,8A\sqrt T),g(T),\tau\bigr)
        \ge\mu\bigl(B_{g(0)}(p,20A\sqrt T),g(0),\tau+T\bigr)-C_0A^{-2}.
    \end{equation}
\end{lemma}

\begin{proof}
    Fix $0<\tau\le A^2T$ and a smooth domain
            $\Omega\subset\subset B_{g(T)}(p,8A\sqrt T)$.
    Let $\phi$ be a minimizer for $\mu(\Omega,g(T),\tau)$.
    Extend $\phi$ by zero outside $\Omega$ and let $u$ be the conjugate
            heat solution given by \eqref{eq:conjugate-density}
            with terminal value $\phi^2$.

    Choose a smooth nonincreasing function $\eta:\mathbb R\to[0,1]$
            such that $\eta=1$ on $(-\infty,0]$, $\eta=0$ on $[1,+\infty)$ and
    \begin{equation}
        \label{eq:cutoff-derivative-estimates}
        |\eta'|^2\le C\eta,\qquad \eta''\ge-C\eta,
    \end{equation}
    where $C\ge2$ is a universal constant
            (see \cite[proof of Theorem~10.1]{Perelman0211} or
            \cite[Lemma~B.1]{DHP2605}).
    Since $\eta'\le0$, we have $\eta'\eta''\le-C\eta\eta'$.
    By integration from $0$ to $r\in[0,1]$, we obtain
            $|\eta'(r)|^2\le C(1-\eta(r)^2)$.
    By \eqref{eq:cutoff-derivative-estimates}, we may increase $C$ so that
            $|\eta'|^2\le C\eta(1-\eta)$.
    Let $d_p(x,t)=d_{g(t)}(p,x)$ and set
    \[
        \varphi(x,t)=\eta\!\left(\frac{d_p(x,t)+A\sqrt t-10A\sqrt T}
            {2A\sqrt T}\right),\qquad 0\le t\le T.
    \]
    Then $\varphi(T)=1$ on $B_{g(T)}(p,8A\sqrt T)$ and
            $\supp\varphi(0)\subset\overline{B_{g(0)}(p,12A\sqrt T)}
            \subset B_{g(0)}(p,20A\sqrt T)$.

    Let $S=\int_M\varphi(0)u(0)\,d\mu_{g(0)}\in(0,1]$.
    By \eqref{eq:cutoff-derivative-estimates}, $\sqrt\varphi$ is Lipschitz.
    At $t=0$, $\sqrt{\varphi u/S}$ is therefore admissible by smooth
            approximation, and we have
    \begin{equation}
        \label{eq:local-entropy-1}
        \mu\bigl(B_{g(0)}(p,20A\sqrt T),g(0),\tau+T\bigr)
            \le\mathcal W\bigl(g(0),\sqrt{\varphi u/S},\tau+T\bigr).
    \end{equation}
    By integration by parts and the identity
            $\Delta u=u(\Delta\log u+|\nabla\log u|^2)$, we have at $t=0$
    \begin{align*}
        &\phantom{{}={}}\int_M\bigl(4|\nabla\sqrt{\varphi u}|^2
            +\mathcal R\varphi u\bigr)\,d\mu_{g(0)}\\
        &=\int_M\varphi u\bigl(\mathcal R-2\Delta\log u-|\nabla\log u|^2\bigr)
            \,d\mu_{g(0)}+4\int_M u|\nabla\sqrt\varphi|^2\,d\mu_{g(0)}.
    \end{align*}
    By \eqref{eq:local-harnack} at $t=0$ and $\log S\le0$, we obtain
    \begin{equation}
        \label{eq:local-entropy-2}
        \begin{aligned}
            &\phantom{{}={}}\mathcal W\bigl(g(0),
                    \sqrt{\varphi u/S},\tau+T\bigr)\\
            &=\frac{\tau+T}{S}\int_M\bigl(4|\nabla\sqrt{\varphi u}|^2
                +\mathcal R\varphi u\bigr)\,d\mu_{g(0)}\\
            &\qquad-\frac1S\int_M\varphi u\log\frac{\varphi u}{S}\,d\mu_{g(0)}
                -n-\frac n2\log\bigl(4\pi(\tau+T)\bigr)\\
            &\le\mu(\Omega,g(T),\tau)+\frac1S\int_M
                \bigl(4(\tau+T)|\nabla\sqrt\varphi|^2-\varphi\log\varphi\bigr)
                u\,d\mu_{g(0)}.
        \end{aligned}
    \end{equation}
    On $\{\varphi=0\}$, the Lipschitz function $\sqrt\varphi$ has zero
            gradient almost everywhere.
    By the chain rule on $\{\varphi>0\}$
            and $|\eta'|^2\le C\eta(1-\eta)$, we therefore have
    \[
        |\nabla\sqrt\varphi|^2\le\frac{C}{16A^2T}(1-\varphi)
            \quad\text{almost everywhere on }M.
    \]
    By $-\varphi\log\varphi\le1-\varphi$, $\tau\le A^2T$ and
            $\int_M u\,d\mu_{g(0)}=1$, we obtain
    \[
        \frac1S\int_M\bigl(4(\tau+T)|\nabla\sqrt\varphi|^2
            -\varphi\log\varphi\bigr)u\,d\mu_{g(0)}\le C\frac{1-S}{S}.
    \]

    It remains to estimate $S$ from below.
    By \cite[Lemma~8.3(a)]{Perelman0211} and \eqref{eq:central-ricci-bound},
            for $0<t\le T$ and $d_p\ge\sqrt t$ we have, in the barrier sense,
    \[
        \Box d_p\ge-\frac{n-1}{\sqrt t}\left(\frac{A}{150n}+1\right)
            \ge-\frac{A}{2\sqrt t}.
    \]
    On $\{0<\varphi<1\}$, we have $d_p\ge9A\sqrt T\ge\sqrt t$.
    Hence $\Box(d_p+A\sqrt t)\ge0$ there in the barrier sense.
    By $\eta'\le0$ and \eqref{eq:cutoff-derivative-estimates}, we obtain
            $\Box\varphi\le C\varphi/(A^2T)$ in the sense of distributions.
    By $\Box^*u=0$, we have
    \[
        \frac{d}{dt}\int_M\varphi u\,d\mu_{g(t)}
            \le\frac{C}{A^2T}\int_M\varphi u\,d\mu_{g(t)}
    \]
    in the sense of distributions on $(0,T)$.
    Since $\varphi(T)=1$ on $\Omega$, we have
    \[
        \lim_{t\to T^-}\int_M\varphi(t)u(t)\,d\mu_{g(t)}
            =\int_\Omega\phi^2\,d\mu_{g(T)}=1.
    \]
    By integration, we obtain $S\ge e^{-C/A^2}$ and hence
    \[
        C\frac{1-S}{S}\le C\bigl(e^{C/A^2}-1\bigr)\le C_0A^{-2}
    \]
    for a universal constant $C_0$.
    By \eqref{eq:local-entropy-1}, \eqref{eq:local-entropy-2} and this bound,
            we obtain \eqref{eq:local-entropy-transport} after taking the
            infimum over all such $\Omega$.
\end{proof}

\subsection{A gap theorem for local entropy}

The following lemma extends Wang's $\mu$-gap theorem
        \cite[Proposition~3.4]{Wang2010} to our setting.
Under a local curvature bound, an initial entropy lower bound close to zero
        implies the three estimates below.
The almost monotonicity estimate supplies both the noncollapsing
        needed for compactness and the entropy bound that identifies the
        limit as Euclidean.

\begin{lemma}
    \label{lem:local-entropy-gap}
    Given $n\ge2$, $\alpha>0$, $Q\ge1$ and $L\ge1$, there is a constant
            $\delta_*(n,\alpha,Q,L)>0$ with the following property.
    Let $(M^n,g(t))$, $t\in[0,T]$, be a smooth complete Ricci flow
            with $\mathcal R_{g(t)}\ge-K_*$ for some $K_*\ge0$,
            and let $p\in M$.
    Suppose that $0<\delta\le\delta_*$ and
    \begin{align}
        &|\Rm|_{g(t)}\le QT^{-1}\quad\text{on }B_{g(t)}(p,\delta^{-1}\sqrt T)
            \quad\text{for all }0\le t\le T,
            \label{eq:entropy-gap-curvature-bound}\\
        &\mu\bigl(B_{g(0)}(p,\delta^{-1}\sqrt T),g(0),T\bigr)\ge-\delta.
            \label{eq:entropy-gap-initial-entropy}
    \end{align}
    Then for every $x\in B_{g(T)}(p,L\sqrt T)$, we have
    \begin{align}
        |\Rm|_{g(T)}(x)&<\alpha T^{-1},
            \label{eq:entropy-gap-curvature}\\
        \VolB_{g(T)}(x,\rho)&\ge(1-\alpha)\omega_n\rho^n
            \quad\text{for all }0<\rho\le L\sqrt T,
            \label{eq:entropy-gap-volume}\\
        \inj_{g(T)}(x)&>L\sqrt T.
            \label{eq:entropy-gap-injectivity}
    \end{align}
\end{lemma}

\begin{proof}
    By scaling, we may assume that $T=4$.
    It suffices to consider $0<\alpha<1$.
    Suppose the lemma is false.
    Then there are $\delta_i\to0$ and complete Ricci flows $(M_i,g_i(t),p_i)$
            which satisfy the hypotheses with $\delta=\delta_i$ and
            $K_*=K_{*,i}$, but at least one of
            \eqref{eq:entropy-gap-curvature}--%
            \eqref{eq:entropy-gap-injectivity}
            fails at some $x_i\in B_{g_i(4)}(p_i,2L)$.

    Let $C$ denote a positive constant depending only on $n$ and $Q$,
            which may vary from line to line.
    Let $A_i=(20\delta_i)^{-1}$, so that $40A_i=2\delta_i^{-1}$.
    By \cite[Proposition~2.6, (2.20)]{Wang2010},
            \eqref{eq:entropy-gap-curvature-bound} and
            \eqref{eq:entropy-gap-initial-entropy}, for $0<\tau\le4$ we have
    \begin{equation}
        \label{eq:gap-initial-entropy}
        \begin{aligned}
            &\phantom{{}\ge{}}\mu\bigl(B_{g_i(0)}(p_i,40A_i),
                    g_i(0),4+\tau\bigr)\\
            &\ge\mu\bigl(B_{g_i(0)}(p_i,40A_i),g_i(0),4\bigr)-C\ge-\delta_i-C.
        \end{aligned}
    \end{equation}
    For all sufficiently large $i$, we have $A_i\ge\max\{1000n,100nQ\}$,
            so \eqref{eq:entropy-gap-curvature-bound} implies
            \eqref{eq:central-ricci-bound} with $A=A_i$.
    By Lemma~\ref{lem:local-entropy-transport} at $T=4$ and
            \eqref{eq:gap-initial-entropy}, we obtain
    \begin{equation}
        \label{eq:gap-middle-entropy}
        \begin{aligned}
            &\phantom{{}\ge{}}\mu\bigl(B_{g_i(4)}(p_i,16A_i),
                    g_i(4),\tau\bigr)\\
        &\ge\mu\bigl(B_{g_i(0)}(p_i,40A_i),g_i(0),4+\tau\bigr)
                -C_0A_i^{-2}\ge-C.
        \end{aligned}
    \end{equation}
    By \eqref{eq:gap-middle-entropy} and the definition of $\nu$, we have
    \begin{equation}
        \label{eq:gap-terminal-entropy}
        \nu\bigl(B_{g_i(4)}(p_i,16A_i),g_i(4),4\bigr)\ge-C.
    \end{equation}

    Next apply Lemma~\ref{lem:local-entropy-transport} with $A=A_i$
            and $T=\tau=2$.
    The radii at times $2$ and $0$ are then
            $8\sqrt2 A_i$ and $20\sqrt2 A_i$, respectively.
    Since $8A_i\le8\sqrt2 A_i$ and $20\sqrt2 A_i\le40A_i$, by domain
            monotonicity of $\mu$ at both times and
            \eqref{eq:entropy-gap-initial-entropy}, we obtain
    \begin{equation}
        \label{eq:gap-middle-entropy-bound}
        \mu\bigl(B_{g_i(2)}(p_i,8A_i),g_i(2),2\bigr)
            \ge-\delta_i-C_0A_i^{-2}\ge-2\delta_i
    \end{equation}
    for all sufficiently large $i$.

    By \cite[Theorem~3.3]{Wang18CambJ}, \eqref{eq:gap-terminal-entropy}
            and \eqref{eq:entropy-gap-curvature-bound}, we have
    \[
        \VolB_{g_i(4)}(p_i,r)\ge C^{-1}r^n\quad\text{for all }0<r\le2.
    \]
    Fix $R>0$.
    By the expanding balls lemma \cite[Lemma~3.1]{ST22JDG},
            for all sufficiently large $i$ we have
    \[
        B_{g_i(0)}(p_i,R)\subset B_{g_i(t)}(p_i,CR)
            \subset B_{g_i(t)}(p_i,2\delta_i^{-1}),\qquad 0\le t\le4.
    \]
    By \eqref{eq:entropy-gap-curvature-bound}, the curvature is uniformly
            bounded on $B_{g_i(0)}(p_i,R)$ for $0\le t\le4$.
    Hence $g_i(t)$ and $g_i(0)$ are uniformly equivalent on this ball.
    In particular, we obtain a noncollapsing estimate at $t=2$, and hence
            a uniform positive lower bound for $\inj_{g_i(2)}(p_i)$
            by the Cheeger-Gromov-Taylor estimate \cite{CGT82JDG}.
    By Hamilton's compactness theorem \cite{Hamilton95AJM} (see also
            \cite[Theorem~1.6]{Topping14Crelle}) and Shi's local estimates
            \cite{Shi89JDG}, a subsequence of $(M_i,g_i(t),p_i)$ converges
            smoothly to a complete Ricci flow $(M_\infty,g_\infty(t),p_\infty)$
            with bounded curvature for $0<t\le4$.

    Fix $\varphi_\infty\in\mathscr S(M_\infty,g_\infty(2))$ and choose a
            smooth domain $\Omega_\infty\subset\subset M_\infty$ containing
            $\supp\varphi_\infty$.
    For all sufficiently large $i$, the image
            of $\Omega_\infty$ under the convergence maps is contained in
            $B_{g_i(2)}(p_i,8A_i)$.
    By \cite[Corollary~2.5]{Wang18CambJ}, domain monotonicity and
            \eqref{eq:gap-middle-entropy-bound}, we have
    \begin{align*}
        \mathcal W(g_\infty(2),\varphi_\infty,2)
            &\ge\mu(\Omega_\infty,g_\infty(2),2)
            \ge\liminf_{i\to\infty}
                \mu\bigl(B_{g_i(2)}(p_i,8A_i),g_i(2),2\bigr)\ge0.
    \end{align*}
    Since $\varphi_\infty$ is arbitrary, we obtain $\mu(g_\infty(2),2)\ge0$.
    By Wang's rigidity theorem \cite[Proposition~3.1]{Wang2010} applied
            to $g_\infty(2+s)$, $0\le s\le2$, the limit is the static Euclidean
            flow on the time interval $[2,4]$.

    Since $x_i\in B_{g_i(4)}(p_i,2L)$, we may pass to a further subsequence
            so that $x_i$ converges to a point in the Euclidean limit.
    By smooth convergence at $t=4$, we obtain \eqref{eq:entropy-gap-curvature},
            \eqref{eq:entropy-gap-volume} and
            \eqref{eq:entropy-gap-injectivity} at $x_i$ for all sufficiently
            large $i$.
    This contradicts the choice of $x_i$.
\end{proof}

\subsection{Point picking and curvature estimates}

The point-picking lemma below shows that a failure of a local curvature
        estimate produces a backward parabolic region with controlled
        curvature.
We then combine this lemma with Lemmas~\ref{lem:local-entropy-transport}
        and~\ref{lem:local-entropy-gap} to obtain a curvature estimate
        from an initial entropy bound, following
        \cite[Proposition~4.3 and Theorem~4.4]{Wang2010}.

\begin{lemma}
    \label{lem:quadratic-point-selection}
    Suppose that $n\ge2$, $K\ge1$ and $A\ge10^8n^3K^2$.
    Let $(M^n,g(t))$, $t\in[0,T]$, be a smooth complete Ricci flow
            and let $p\in M$.
    Assume that for some $t_0\in(0,T]$ and
            $x_0\in B_{g(t_0)}(p,K\sqrt{t_0})$, we have
    \[
        |\Rm|_{g(t_0)}(x_0)\ge\frac{A}{200nK^2t_0}.
    \]
    Then there exist $\bar p\in M$ and $\bar t\in(0,t_0]$ such that
    \begin{equation}
        \label{eq:selected-time-buffer}
        \bar Q:=|\Rm|_{g(\bar t)}(\bar p)\ge\frac{A}{800nK^2\bar t}
                \ge\frac{2}{\bar t},
    \end{equation}
    and for all $t\in[\bar t-\bar Q^{-1},\bar t]$, we have
    \begin{align}
        &B_{g(t)}\left(\bar p,\sqrt{\frac{A}{5000n\bar Q}}\right)
            \subset B_{g(t)}(p,2K\sqrt t),
            \label{eq:selected-ball-inclusion}\\
        &|\Rm|_{g(t)}\le4\bar Q\quad\text{on}\quad
            B_{g(t)}\left(\bar p,\sqrt{\frac{A}{5000n\bar Q}}\right).
            \label{eq:selected-cylinder}
    \end{align}
\end{lemma}

\begin{proof}
    We use Wang's point-picking argument
            \cite[Proposition~4.1 and Remark~4.2]{Wang2010},
            see also \cite[proof of Theorem~10.1, Claims~1 and~2]
            {Perelman0211} and \cite[Lemma~5.1]{ST22JDG}
            for related point-picking arguments.

    Write $d_p(x,t):=d_{g(t)}(p,x)$.
    For $0<t\le t_0$ and $x\in B_{g(t)}(p,2K\sqrt t)$, consider
    \[
        q(x,t):=\sqrt{|\Rm|_{g(t)}(x)}
                \bigl(2K\sqrt t-d_p(x,t)\bigr).
    \]
    Let $(\bar p,\bar t)$ be a point where $q$ attains its maximum and write
            $\bar Q=|\Rm|_{g(\bar t)}(\bar p)$.
    By the assumption for $(x_0,t_0)$, we have
    \[
        4K^2\bar Q\bar t\ge q(\bar p,\bar t)^2\ge q(x_0,t_0)^2
                \ge K^2t_0|\Rm|_{g(t_0)}(x_0)\ge\frac{A}{200n},
    \]
    which implies \eqref{eq:selected-time-buffer}.
    Let
    \[
        r_0:=\frac{2K\sqrt{\bar t}-d_p(\bar p,\bar t)}5
                =\frac{q(\bar p,\bar t)}{5\sqrt{\bar Q}}
                \ge\sqrt{\frac{A}{5000n\bar Q}}\ge\frac{4K}{\sqrt{\bar Q}}.
    \]
    For every $t\in[\bar t-\bar Q^{-1},\bar t]$ and
            $x\in B_{g(t)}(p,2K\sqrt{\bar t}-3r_0)$, we have
    \begin{equation}
        \label{eq:curvature-bound-selected-cylinder}
        |\Rm|_{g(t)}(x)
                \le\left(\frac{q(\bar p,\bar t)}{2K\sqrt{t}-d_p(x,t)}\right)^2
                \le\frac{25\bar Qr_0^2}{\big(3r_0-2K\sqrt{\bar t-t}\big)^2}
                \le4\bar Q,
    \end{equation}
    where we used $\sqrt{\bar t}-\sqrt t\le\sqrt{\bar t-t}$ and
            $2K/\sqrt{\bar Q}\le r_0/2$.

    Since $2K\sqrt{\bar t}-3r_0\le2K\sqrt t$ for all
            $t\in[\bar t-\bar Q^{-1},\bar t]$, it suffices to show that
    \begin{equation}
        \label{eq:selected-ball-inclusion-2}
        B_{g(t)}(\bar p,r_0)\subset B_{g(t)}(p,2K\sqrt{\bar t}-3r_0).
    \end{equation}
    By \eqref{eq:curvature-bound-selected-cylinder}, we can apply the
            shrinking balls lemma \cite[Lemma~3.2]{ST22JDG} on $[t,\bar t]$,
            with $f=2\sqrt{\bar Q}$, to obtain
    \[
        B_{g(t)}(p,2K\sqrt{\bar t}-4r_0)
                \supset B_{g(\bar t)}(p,2K\sqrt{\bar t}
                -4r_0-\beta_n\sqrt{\bar Q}(\bar t-t)),
    \]
    where $\beta_n:=8\sqrt{2/3}(n-1)$ is the constant in
            \cite[Lemma~3.2]{ST22JDG}.
    Since $r_0\sqrt{\bar Q}\ge\sqrt{A/(5000n)}>8n>\beta_n$, we have
            $\beta_n\sqrt{\bar Q}(\bar t-t)<r_0$.
    But $d_p(\bar p,\bar t)=2K\sqrt{\bar t}-5r_0$, so $\bar p\in
            B_{g(t)}(p,2K\sqrt{\bar t}-4r_0)$.
    This implies \eqref{eq:selected-ball-inclusion-2} and completes the proof.
\end{proof}

The following proposition provides a rough curvature estimate on large balls,
        which we refine in the next subsection to prove pseudolocality.

\begin{proposition}
    \label{prop:curvature-improvement}
    Given $n\ge2$, there is a constant $A_n\ge1000n$, depending only on $n$,
            with the following property.
    Let $(M^n,g(t))$, $t\in[0,T]$, be a smooth complete Ricci flow with
            $\mathcal R_{g(t)}\ge-K_*$ for some $K_*\ge0$ and let $p\in M$.
    Suppose that $K\ge1$, $A\ge A_nK^2$ and
    \begin{equation}
        \label{eq:bootstrap-entropy}
        \mu\bigl(B_{g(0)}(p,20A\sqrt\tau),g(0),\tau\bigr)
        \ge-A^{-2}\quad\text{for all}\quad0<\tau\le T.
    \end{equation}
    Then we have
    \begin{equation}
        \label{eq:strict-curvature-improvement}
        |\Rm|_{g(t)}(x)<\frac{A}{200nK^2\cdot t}
                \quad\text{on}\quad B_{g(t)}(p,K\sqrt t)
                \quad\text{for all}\quad0<t\le T.
    \end{equation}
\end{proposition}

\begin{proof}
    Let $C_0>0$ be the constant in Lemma~\ref{lem:local-entropy-transport}
            and let $\delta_n:=\min\{1,\delta_*\}$, where $\delta_*$ is the
            constant in Lemma~\ref{lem:local-entropy-gap} with $\alpha=1/2$,
            $Q=4$ and $L=1$.
    Choose $A_n$, depending only on $n$, such that
    \[
        A_n\ge\max\{10^8n^3,5000n\delta_n^{-2}\},
        \qquad (1+C_0)A_n^{-2}\le\delta_n.
    \]

    We first prove \eqref{eq:strict-curvature-improvement} under the
            additional assumption \eqref{eq:central-ricci-bound}.
    Suppose the proposition fails with this additional assumption.
    Then there exist $t_0\in(0,T]$ and $x_0\in B_{g(t_0)}(p,K\sqrt{t_0})$
            such that
    \[
        |\Rm|_{g(t_0)}(x_0)\ge\frac{A}{200nK^2\cdot t_0}.
    \]
    By Lemma~\ref{lem:quadratic-point-selection}, we obtain $(\bar p,\bar t)$
            with $\bar t\in(0,t_0]$ and $\bar Q=|\Rm|_{g(\bar t)}(\bar p)$
            satisfying \eqref{eq:selected-time-buffer},
            \eqref{eq:selected-ball-inclusion} and
            \eqref{eq:selected-cylinder}.
    For all $t\in[\bar t-\bar Q^{-1},\bar t]$, by the choice of $A_n$ and
            \eqref{eq:selected-ball-inclusion}, we have
    \begin{equation}
        \label{eq:ball-inclusion-for-entropy-transport}
        \begin{split}
            B_{g(t)}(\bar p,\delta_n^{-1}\bar Q^{-1/2})&\subset
                    B_{g(t)}\left(\bar p,\sqrt{\frac{A}{5000n\bar Q}}\right)\\
            &\subset B_{g(t)}(p,2K\sqrt t)\subset B_{g(t)}(p,8A\sqrt t).
        \end{split}
    \end{equation}
    Then we can apply Lemma~\ref{lem:local-entropy-transport} with
            $T=\bar t-\bar Q^{-1}$ and $\tau=\bar Q^{-1}$, together with
            domain monotonicity and \eqref{eq:bootstrap-entropy}, to obtain
    \begin{equation}
        \label{eq:entropy-gap-initial-entropy-2}
        \begin{split}
            &\quad\quad\mu\bigl(B_{g(\bar t-\bar Q^{-1})}
                    (\bar p,\delta_n^{-1}\bar Q^{-1/2}),
                    g(\bar t-\bar Q^{-1}),\bar Q^{-1}\bigr)\\
            &\quad\ge\mu\bigl(B_{g(0)}(p,20A\sqrt{\bar t}),
                    g(0),\bar t\bigr)-C_0A^{-2}\\
            &\quad\ge-(1+C_0)A^{-2}\ge-\delta_n.
        \end{split}
    \end{equation}
    With \eqref{eq:ball-inclusion-for-entropy-transport},
            \eqref{eq:selected-cylinder} and
            \eqref{eq:entropy-gap-initial-entropy-2} established,
            we can apply Lemma~\ref{lem:local-entropy-gap} to
            $g(\bar t-\bar Q^{-1}+s)$, $s\in[0,\bar Q^{-1}]$, with
            $\delta=\delta_n$, $Q=4$, $\alpha=1/2$, and $L=1$ to obtain
    \[
        |\Rm|_{g(\bar t)}(\bar p)<\bar Q/2,
    \]
    which contradicts the definition of $\bar Q$.
    This proves \eqref{eq:strict-curvature-improvement} under the additional
            assumption \eqref{eq:central-ricci-bound}.

    We now remove the additional assumption.
    Suppose there is a first time $t_1\in(0,T]$ such that
    \begin{equation}
        \label{eq:central-ricci-bound-failure}
        |\Rm|_{g(t)}\le\frac{A}{100n\cdot t}\quad\text{on}\quad
                B_{g(t)}(p,\sqrt t)\quad\text{for all}\quad0<t\le t_1,
    \end{equation}
    but
    \begin{equation}
        \label{eq:central-ricci-bound-failure-2}
        |\Rm|_{g(t_1)}=\frac{A}{100n\cdot t_1}\quad\text{at some point in}\quad
                \overline{B_{g(t_1)}(p,\sqrt{t_1})}.
    \end{equation}
    So \eqref{eq:central-ricci-bound} holds for all $0<t\le t_1$.
    By applying what we have just proved with $K=1$ and $T=t_1$, we obtain
    \[
        |\Rm|_{g(t)}<\frac{A}{200n\cdot t}\quad\text{on}\quad
                B_{g(t)}(p,\sqrt t)\quad\text{for all}\quad0<t\le t_1,
    \]
    which contradicts \eqref{eq:central-ricci-bound-failure-2}.
    Therefore, the curvature bound in \eqref{eq:central-ricci-bound-failure},
            and hence \eqref{eq:central-ricci-bound}, holds for all $0<t\le T$.
    This completes the proof.
\end{proof}

\subsection{Pseudolocality under a global scalar curvature lower bound}

We now prove all three conclusions of Theorem~\ref{thm:local-pseudolocality}
        under a uniform scalar curvature lower bound on $M\times[0,T]$.
Following \cite[Theorem~4.5]{Wang2010}, we refine the rough curvature
        estimate of Proposition~\ref{prop:curvature-improvement} by applying
        Lemma~\ref{lem:local-entropy-gap} on the second half of each time
        interval.

\begin{proposition}
    \label{prop:scalar-bounded-pseudolocality}

    Given $n\ge2$ and $\alpha\in(0,(100n)^{-1})$, there is a constant
            $\delta_0(n,\alpha)>0$ such that
            Theorem~\ref{thm:local-pseudolocality} holds with
            $\delta=\delta_0$ under the additional assumption that
            $\mathcal R_{g(t)}\ge-K_*$ on $M\times[0,T]$ for some $K_*\ge0$.
\end{proposition}

\begin{proof}
    Let $C_0$ and $A_n$ be the constants in
            Lemma~\ref{lem:local-entropy-transport} and
            Proposition~\ref{prop:curvature-improvement}, respectively.
    Choose $K$, depending only on $n$ and $\alpha$, such that
    \[
        K\ge\max\{A_n,1+C_0\},\qquad
        K^{-1}\le\delta_*(n,\alpha/2,A_n,2\alpha^{-1}),
    \]
    where $\delta_*$ is the constant in Lemma~\ref{lem:local-entropy-gap},
            and let $\delta_0:=(20A_nK^2)^{-1}$.
    By applying Proposition~\ref{prop:curvature-improvement} with $A=A_nK^2$,
            we obtain
    \begin{equation}
        \label{eq:improved-large-ball-bound}
        |\Rm|_{g(s)}\le\frac{A_n}{200n\cdot s}
                \quad\text{on}\quad B_{g(s)}(p,K\sqrt s)
                \quad\text{for all}\quad0<s\le T.
    \end{equation}

    Fix any $0<t\le T$.
    By \eqref{eq:improved-large-ball-bound}, we can apply
            Lemma~\ref{lem:local-entropy-transport} on $[0,t/2]$
            with $\tau=t/2$ and $A=K$, together with domain monotonicity,
            to obtain
    \begin{equation}
        \begin{split}
            &\quad\quad\mu\bigl(B_{g(t/2)}(p,K\sqrt{t/2}),g(t/2),t/2\bigr)\\
            &\quad\ge\mu\bigl(B_{g(0)}(p,20K\sqrt{t/2}),g(0),t\bigr)
                    -C_0K^{-2}\\
            &\quad\ge-\delta_0^2-C_0K^{-2}
                    \ge-(1+C_0)K^{-2}\ge-K^{-1}.
        \end{split}
    \end{equation}
    Combining this with \eqref{eq:improved-large-ball-bound}, we can apply
            Lemma~\ref{lem:local-entropy-gap} to $g(t/2+s)$, $0\le s\le t/2$,
            with $\delta=K^{-1}$, $\alpha/2$ in place of $\alpha$,
            $Q=A_n$ and $L=2\alpha^{-1}$ to obtain, for all $x\in
            B_{g(t)}(p,\sqrt2\alpha^{-1}\sqrt{t})$,
    \begin{equation}
        \label{eq:local-curvature-volume-injectivity}
        \begin{split}
            |\Rm|_{g(t)}(x)&<\alpha t^{-1},\\
            \VolB_{g(t)}(x,\rho)&\ge(1-\alpha/2)\omega_n\rho^n
                \quad\text{for all}\quad0<\rho\le\sqrt2\alpha^{-1}\sqrt{t},\\
            \inj_{g(t)}(x)&>\sqrt2\alpha^{-1}\sqrt{t}.
        \end{split}
    \end{equation}
    These estimates imply \eqref{eq:local-conclusions}.
    Since $t$ is arbitrary, this completes the proof.
\end{proof}

\subsection{Removing the global scalar curvature lower bound}

We now shift the initial time to $\varepsilon>0$ and use Chen's scalar
        curvature estimate \cite[Corollary~2.3(i)]{Chen09JDG}.
The following lemma supplies the entropy estimate needed to apply
        Proposition~\ref{prop:scalar-bounded-pseudolocality}.
For a related estimate for the entropy without the scalar curvature term
        on a fixed interval, see \cite[Proposition~2.7]{Wang2010}.

\begin{lemma}
    \label{lem:local-entropy-metric-comparison}
    Let $g(t)$, $t\in[0,T]$, be a smooth family of Riemannian metrics
            on $M$ and let $U\subset\subset M$ be open.
    For all sufficiently small $\varepsilon>0$, there are
            $\lambda(\varepsilon)\in[1/2,1)$ and $b(\varepsilon)\ge0$
            with $\lambda(\varepsilon)\to1$ and $b(\varepsilon)\to0$ as
            $\varepsilon\to0^+$ such that
    \begin{equation}
        \label{eq:local-entropy-metric-comparison}
        \mu(V,g(\varepsilon),\tau)
        \ge\mu(V,g(0),\lambda(\varepsilon)\tau)-b(\varepsilon)
    \end{equation}
    for all open $V\subset U$ and all $0<\tau\le T$.
    The functions $\lambda$ and $b$ may depend on $g(t)$, $T$ and $U$,
            but are independent of $V$ and $\tau$.
\end{lemma}

\begin{proof}
    Let $g_0:=g(0)$ and
    \[
        \rho_\varepsilon:=\frac{d\mu_{g(\varepsilon)}}{d\mu_{g_0}}
                \to1\quad\text{in }C^\infty(\overline U)
                \quad\text{as}\quad\varepsilon\to0^+.
    \]
    Since $\varepsilon>0$ is small, we may choose
            $\lambda(\varepsilon)\in[1/2,1)$ with $\lambda(\varepsilon)\to1$
            such that
    \begin{equation}
        \label{eq:initial-metric-comparison}
        \lambda(\varepsilon) g_0\le g(\varepsilon)
        \le \lambda(\varepsilon)^{-1}g_0\quad\text{on}\quad U.
    \end{equation}

    Fix an open set $V\subset U$, $\varphi\in\mathscr S(V,g(\varepsilon))$
            and $0<\tau\le T$.
    Let
    \[
        \varphi_0:=\sqrt{\rho_\varepsilon}\varphi\in\mathscr S(V,g_0).
    \]
    By expanding the square and integrating by parts, we obtain
    \begin{align*}
        \int_V|\nabla\varphi_0|_{g_0}^2\,d\mu_{g_0}
                &=\int_V\left(\rho_\varepsilon|\nabla\varphi|_{g_0}^2
                +\varphi\langle\nabla\varphi,
                \nabla\rho_\varepsilon\rangle_{g_0}
                +\frac{\varphi^2}{4\rho_\varepsilon}
                |\nabla\rho_\varepsilon|_{g_0}^2\right)\,d\mu_{g_0}\\
        &=\int_V\left(|\nabla\varphi|_{g_0}^2-\frac{\varphi^2}{2}
                \frac{\Delta_{g_0}\rho_\varepsilon}{\rho_\varepsilon}
                +\frac{\varphi^2}{4}|\nabla\log\rho_\varepsilon|_{g_0}^2
                \right)\,d\mu_{g(\varepsilon)}\\
        &=\int_V\left(|\nabla\varphi|_{g_0}^2-\frac{\varphi^2}{2}
                \Delta_{g_0}\log\rho_\varepsilon
                -\frac{\varphi^2}{4}|\nabla\log\rho_\varepsilon|_{g_0}^2
                \right)\,d\mu_{g(\varepsilon)}.
    \end{align*}
    By the definition of $\mathcal W$ and \eqref{eq:initial-metric-comparison},
            we have
    \begin{align*}
        &\qquad\quad\mathcal W(g_0,\varphi_0,\lambda(\varepsilon)\tau)
                +n+\frac n2\log(4\pi\lambda(\varepsilon)\tau)\\
        &\qquad=\int_V\bigl(\lambda\tau
                \mathcal R_{g_0}\varphi_0^2
                +4\lambda\tau|\nabla\varphi_0|_{g_0}^2
                -\varphi_0^2\log\varphi_0^2\bigr)\,d\mu_{g_0}\\
        &\qquad=\int_V\bigl(\lambda\tau\mathcal R_{g_0}\varphi^2
                +4\lambda\tau|\nabla\varphi|_{g_0}^2
                -\varphi^2\log\varphi^2\bigr)
                \,d\mu_{g(\varepsilon)}\\
        &\qquad\qquad-\int_V\bigl(2\lambda\tau
                \Delta_{g_0}\log\rho_\varepsilon
                +\lambda\tau|\nabla\log\rho_\varepsilon|_{g_0}^2
                +\log\rho_\varepsilon\bigr)
                \varphi^2\,d\mu_{g(\varepsilon)}\\
        &\qquad\le\mathcal W(g(\varepsilon),\varphi,\tau)
                +n+\frac n2\log(4\pi\tau)\\
        &\qquad\qquad+\tau\int_V\bigl(\lambda\mathcal R_{g_0}
                -\mathcal R_{g(\varepsilon)}
                -2\lambda\Delta_{g_0}\log\rho_\varepsilon
                -(\log\rho_\varepsilon)/\tau\bigr)
                \varphi^2\,d\mu_{g(\varepsilon)}.
    \end{align*}
    By smooth convergence on $\overline U$, using $\tau\le T$ and
            $\int_V\varphi^2\,d\mu_{g(\varepsilon)}=1$, we obtain
    \[
        \mathcal W(g_0,\varphi_0,\lambda(\varepsilon)\tau)
        \le\mathcal W(g(\varepsilon),\varphi,\tau)+b(\varepsilon),
    \]
    for some $b(\varepsilon)\ge0$ with $b(\varepsilon)\to0$
            independently of $V$, $\tau$ and $\varphi$.
    Therefore, \eqref{eq:local-entropy-metric-comparison} follows from
            taking the infimum over $\varphi$.
\end{proof}

\begin{proof}[Proof of Theorem~\ref{thm:local-pseudolocality}]
    Let $\delta:=\delta_0/2$, where $\delta_0$ is the constant in
            Proposition~\ref{prop:scalar-bounded-pseudolocality}.
    Fix small $\varepsilon>0$ and consider the flow
    \[
        g_\varepsilon(s):=g(\varepsilon+s),\qquad s\in[0,T-\varepsilon].
    \]
    By Chen's estimate \eqref{eq:scalar-lower-bound-2}, we have
    \[
        \mathcal R_{g_\varepsilon(s)}
        \ge-\frac{n}{2(\varepsilon+s)}\ge-\frac n{2\varepsilon}
        \quad\text{on}\quad M\times[0,T-\varepsilon].
    \]

    Choose an open set $U$ such that $B_{g(s)}(p,\delta_0^{-1}\sqrt T)
            \subset U\subset\subset M$ for all $0\le s\le T$ and let
            $\lambda$, $b$ be as in
            Lemma~\ref{lem:local-entropy-metric-comparison}.
    For sufficiently small $\varepsilon$, we have $g(\varepsilon)\ge g_0/2$
            on $U$.
    Since $\lambda(\varepsilon)\ge1/2$, we have for all $0<\tau\le T$,
    \begin{equation}
        \label{eq:shifted-ball-inclusion}
        B_{g(\varepsilon)}(p,\delta_0^{-1}\sqrt\tau)
        \subset B_{g_0}(p,\sqrt2\delta_0^{-1}\sqrt\tau)
        \subset B_{g_0}(p,\delta^{-1}\sqrt{\lambda(\varepsilon)\tau}).
    \end{equation}
    By Lemma~\ref{lem:local-entropy-metric-comparison},
            \eqref{eq:shifted-ball-inclusion} and
            \eqref{eq:local-entropy-hypothesis},
            together with domain monotonicity, we obtain for all $0<\tau\le T$
            and all sufficiently small $\varepsilon>0$,
    \begin{equation}
        \label{eq:shifted-entropy-hypothesis}
        \begin{split}
            &\qquad\quad\mu\bigl(B_{g(\varepsilon)}(p,\delta_0^{-1}\sqrt\tau),
                    g(\varepsilon),\tau\bigr)\\
            &\qquad\ge\mu\bigl(B_{g_0}(p,
                    \delta^{-1}\sqrt{\lambda(\varepsilon)\tau}),
                    g_0,\lambda(\varepsilon)\tau\bigr)-b(\varepsilon)\\
            &\qquad\ge-\delta^2-b(\varepsilon)\ge-\delta_0^2.
        \end{split}
    \end{equation}

    For any $t\in(0,T]$ and all sufficiently small $0<\varepsilon<t$,
            we can apply Proposition~\ref{prop:scalar-bounded-pseudolocality}
            to $g_\varepsilon$.
    For simplicity, we use the stronger estimates
            \eqref{eq:local-curvature-volume-injectivity}.
    By applying \eqref{eq:local-curvature-volume-injectivity} with
            $t-\varepsilon$ in place of $t$ and letting $\varepsilon\to0^+$, we
            obtain \eqref{eq:local-conclusions}.
\end{proof}

\section{Geometric consequences}
\label{sec:geometric-consequences}

We apply Theorem~\ref{thm:local-pseudolocality} to extend Perelman's
        pseudolocality theorem and Wang's formulation of the Tian–Wang's
        version to arbitrary smooth complete Ricci flows, obtaining estimates
        for curvature, volume ratios and injectivity radii in a definite small
        time interval in both cases.
The same estimates hold under local lower bounds for Ricci curvature and
        injectivity radius.

For an open set $\Omega\subset M$, its isoperimetric constant is
\[
    \mathbf I(\Omega,g):=\inf_{D\subset\subset\Omega}
        \frac{\Area_g(\partial D)}{\Vol_g(D)^{(n-1)/n}}.
\]
The infimum is taken over smooth domains $D\subset\subset\Omega$, as in
        \cite[(3.18)]{Wang18CambJ}.
We write $\mathbf I_n:=n\omega_n^{1/n}$ for the isoperimetric constant
        of Euclidean space.

\subsection{Scalar curvature lower bound and
        almost Euclidean isoperimetric bound}

Wang's entropy estimate \cite[Lemma~3.5, (3.25)]{Wang18CambJ} allows us
        to apply Theorem~\ref{thm:local-pseudolocality} under Perelman's
        initial hypotheses \cite[Theorem~10.1]{Perelman0211}.

\begin{corollary}[Scalar curvature lower bound and
        almost Euclidean isoperimetric bound]
    \label{cor:local-isoperimetry}
    Given $n\ge2$ and $\alpha>0$, there are constants
            $\varepsilon(n,\alpha)\in(0,1)$ and $\eta(n,\alpha)\in(0,1/4]$
            with the following property.
    Let $(M^n,g(t))$, $t\in[0,T]$, be a smooth complete Ricci flow with
            $g(0)=g_0$.
    Suppose that, for some $p\in M$, $r>0$ and $\Lambda\ge0$,
    \[
        \mathcal R_{g_0}\ge-\Lambda\quad\text{on}\quad B_{g_0}(p,r),
        \qquad
        \mathbf I(B_{g_0}(p,r),g_0)\ge(1-\varepsilon)\mathbf I_n.
    \]
    Then, for all $0<t\le\min\{(\eta r)^2,\eta^2\Lambda^{-1},T\}$ and
            $x\in B_{g_0}(p,r/2)$, we have
    \begin{equation}
        \label{eq:geometric-conclusions}
        \begin{aligned}
            |\Rm|_{g(t)}(x)&\le\alpha t^{-1},\\
            \VolB_{g(t)}(x,\rho)&\ge(1-\alpha)\omega_n\rho^n
                    \quad\text{for all}\quad0<\rho\le\alpha^{-1}\sqrt t,\\
            \inj_{g(t)}(x)&\ge\alpha^{-1}\sqrt t.
        \end{aligned}
    \end{equation}
    Moreover, $B_{g(t)}(p,r/4)\subset B_{g_0}(p,r/2)$ for all such $t$.
\end{corollary}

\begin{proof}
    The proof follows Wang's argument in
            \cite[proof of Corollary~4.11]{Wang2010},
            using Theorem~\ref{thm:local-pseudolocality} in place of his
            Corollary~4.6.
    We provide details here for completeness.

    We may assume $0<\alpha<(100n)^{-1}$.
    Let $\delta(n,\alpha)>0$ be the constant in
            Theorem~\ref{thm:local-pseudolocality} and let $\beta_n>0$
            be the constant in the shrinking balls lemma
            \cite[Corollary~3.3]{ST22JDG}.
    Choose $\varepsilon\in(0,1)$ and $\eta\in(0,1/4]$ so that
    \[
        n\log(1-\varepsilon)\ge-\frac{\delta^2}{2},\qquad
        \eta\le\frac{\delta}{2},\qquad
        \beta_n\sqrt{\alpha}\,\eta\le\frac14.
    \]
    Let $\hat T:=\min\{(\eta r)^2,\eta^2\Lambda^{-1},T\}$.

    Fix $q\in B_{g_0}(p,r/2)$.
    Since $\delta^{-1}\sqrt{\hat T}\le r/2$, we have
            $B_{g_0}(q,\delta^{-1}\sqrt{\hat T})\subset B_{g_0}(p,r)$.
    By domain monotonicity and Wang's entropy estimate
            \cite[Lemma~3.5, (3.25)]{Wang18CambJ}, we obtain
    \begin{align*}
        &\nu\bigl(B_{g_0}(q,\delta^{-1}\sqrt{\hat T}),g_0,\hat T\bigr)
                \ge\nu(B_{g_0}(p,r),g_0,\hat T)\\
        &\qquad\ge n\log(1-\varepsilon)-\Lambda\hat T
                \ge-\frac{\delta^2}{2}-\eta^2\ge-\delta^2.
    \end{align*}
    By applying Theorem~\ref{thm:local-pseudolocality} at each such $q$,
            we obtain \eqref{eq:geometric-conclusions} on $B_{g_0}(p,r/2)$
            for $0<t\le\hat T$.
    Since $\beta_n\sqrt{\alpha t}\le\beta_n\sqrt{\alpha}\,\eta r\le r/4$,
            by the curvature estimate and the shrinking balls lemma
            \cite[Corollary~3.3]{ST22JDG}, we have
            $B_{g(t)}(p,r/4)\subset B_{g_0}(p,r/2)$.
\end{proof}

\begin{remark}
    Since $\eta\le1/4$, by taking $\Lambda=r^{-2}$, we have
            $|\Rm|_{g(t)}\le\alpha/t$ on $B_{g(t)}(p,\eta r)$ for
            $0<t\le\min\{T,(\eta r)^2\}$.
    This extends the curvature estimate in \cite[Theorem~10.1]{Perelman0211}
            to arbitrary smooth complete Ricci flows.
\end{remark}

\subsection{Almost nonnegative Ricci curvature and
        almost Euclidean volume bound}

We extend Wang's formulation \cite[Corollary~4.12]{Wang2010} of the
        Tian--Wang's version of pseudolocality theorem
        \cite[Theorem~3.1]{TW15JAMS} to arbitrary smooth complete Ricci flows.

\begin{corollary}[Almost nonnegative Ricci curvature and
        almost Euclidean volume bound]
    \label{cor:local-ricci-volume}
    Given $n\ge2$ and $\alpha>0$, there is a constant
            $\varepsilon(n,\alpha)\in(0,1)$ with the following property.
    Let $(M^n,g(t))$, $t\in[0,T]$, be a smooth complete Ricci flow with
            $g(0)=g_0$.
    Suppose that, for some $p\in M$ and $r>0$,
    \begin{align*}
        &\Ric_{g_0}\ge-(n-1)\varepsilon^2r^{-2}
                \quad\text{on}\quad B_{g_0}(p,r),\\
        &\VolB_{g_0}(p,r)\ge(1-\varepsilon)\omega_n r^n.
    \end{align*}
    Then \eqref{eq:geometric-conclusions} holds for all
    \[
        0<t\le\min\{(\varepsilon r)^2,T\}\quad\text{and}\quad
        x\in B_{g(t)}(p,\alpha^{-1}\sqrt t).
    \]
\end{corollary}

\begin{proof}
    By scaling and restriction in time, we may assume
            $r=1$ and $T\le\varepsilon^2$.
    We may also assume $0<\alpha<(100n)^{-1}$.
    Let $\delta(n,\alpha)>0$ be the constant in
            Theorem~\ref{thm:local-pseudolocality}.
    Choose $\varepsilon>0$ sufficiently small so that we can apply
            \cite[Theorem~1.1]{CM20IMRN} on $B_{g_0}(p,1)$ with $N=n$, $K=0$,
            $\eta=\varepsilon$, $(n-1)\varepsilon^2$ in place of $\varepsilon$
            and $\delta^{-1}\sqrt{T}$ in place of $\delta$ to obtain
    \[
        \frac{\mathbf I(B_{g_0}(p,\delta^{-1}\sqrt T),g_0)}{\mathbf I_n}
                \ge 1-C_n\left(\frac{\varepsilon}{\delta}+\varepsilon
                +(n-1)\varepsilon^2\right),
    \]
    where $C_n>0$ depends only on $n$.
    By Wang's entropy estimate \cite[Lemma~3.5, (3.25)]{Wang18CambJ} and
            shrinking $\varepsilon(n,\delta)$ if necessary, we have
    \begin{align*}
        &\quad\qquad\nu(B_{g_0}(p,\delta^{-1}\sqrt T),g_0,T)\\
        &\qquad\ge n\log\frac{\mathbf I(B_{g_0}(p,\delta^{-1}\sqrt T),g_0)}
                {\mathbf I_n}-n(n-1)\varepsilon^2 T\\
        &\qquad\ge-\delta^2.
    \end{align*}
    Then we obtain the conclusion by applying
            Theorem~\ref{thm:local-pseudolocality}.
\end{proof}

\subsection{Ricci curvature lower bound and injectivity radius bound}

We use Corollary~\ref{cor:local-isoperimetry} to prove a local version of
        our global pseudolocality theorem \cite[Theorem~1.1]{HP2610b}.

\begin{corollary}[Ricci curvature lower bound and injectivity radius bound]
    \label{cor:local-ricci-injectivity}
    Given $n\ge2$ and $\alpha>0$, there is a constant
            $\tau_0(n,\alpha)>0$ with the following property.
    Let $(M^n,g(t))$, $t\in[0,T]$, be a smooth complete Ricci flow with
            $g(0)=g_0$.
    Suppose that, for some $p\in M$, $r,i_0>0$ and $K\ge0$,
    \[
        \Ric_{g_0}\ge-K\quad\text{and}\quad
        \inj_{g_0}\ge i_0\quad\text{on}\quad B_{g_0}(p,r).
    \]
    Let $\hat T:=\tau_0\min\{r^2,i_0^2,K^{-1}\}$.
    Then \eqref{eq:geometric-conclusions} holds for all
    \[
        0<t\le\min\{\hat T,T\}\quad\text{and}\quad x\in B_{g_0}(p,r/2).
    \]
    Moreover, $B_{g(t)}(p,r/4)\subset B_{g_0}(p,r/2)$ for all such $t$.
\end{corollary}

\begin{proof}
    By scaling, we may assume $\min\{r,i_0,K^{-1/2}\}=1$.
    Then $r\ge1$, $i_0\ge1$ and $K\le1$.
    Let $\varepsilon,\eta>0$ be as in Corollary~\ref{cor:local-isoperimetry}.
    By shrinking $\eta$ if necessary, we may assume
            $\beta_n\sqrt\alpha\,\eta\le1/4$, where $\beta_n$ is the constant
            in the shrinking balls lemma \cite[Corollary~3.3]{ST22JDG}.

    Fix $q\in B_{g_0}(p,r/2)$.
    By applying the local $W^{1,2n}$ harmonic radius estimate of Anderson
            and Cheeger \cite[Theorem~0.3]{AC92JDG} to $B_{g_0}(q,1/2)\subset
            B_{g_0}(p,r)$, there exists $\rho_0(n,\varepsilon)\in(0,1/4)$
            with $n\rho_0^2\le1$ such that $B_{g_0}(q,\rho_0)$ admits harmonic
            coordinates satisfying
    \[
        (1-\varepsilon)^{\frac{1}{n-1}}g_{\mathrm E}
                \le g_0\le(1-\varepsilon)^{-\frac{1}{n-1}}g_{\mathrm E}.
    \]
    By similar argument as in \cite[proof of Lemma~4.1]{HP2610b}, we have
    \[
        \mathbf I(B_{g_0}(q,\rho_0),g_0)\ge(1-\varepsilon)\mathbf I_n.
    \]

    By applying Corollary~\ref{cor:local-isoperimetry} with radius $\rho_0$ and
            $\Lambda=\rho_0^{-2}$ at each such $q$, we obtain
            \eqref{eq:geometric-conclusions} on $B_{g_0}(p,r/2)$ for all
            $0<t\le\min\{(\eta\rho_0)^2,T\}$.
    Therefore, we can take $\tau_0:=(\eta\rho_0)^2$.
    The inclusion assertion follows from the shrinking balls lemma
            \cite[Corollary~3.3]{ST22JDG} as in
            the proof of Corollary~\ref{cor:local-isoperimetry}.
\end{proof}

\raggedbottom
\bibliographystyle{amsplain}
\bibliography{refs2}

@misc {Bamler2008,
    AUTHOR = {Bamler, Richard H.},
     TITLE = {Entropy and heat kernel bounds on a {R}icci flow background},
      YEAR = {2020},
    EPRINT = {2008.07093},
ARCHIVEPREFIX = {arXiv},
PRIMARYCLASS = {math.DG},
      NOTE = {\href{https://arxiv.org/pdf/2008.07093}{arXiv:2008.07093}},
       URL = {https://arxiv.org/abs/2008.07093},
}

@misc{DHP2605,
    AUTHOR = {Ding, Hongting and Huang, Shaochuang and Peng, Zhuo},
     TITLE = {On an invariant curvature cone along {$4$}-dimensional
              {Ricci} flow},
      YEAR = {2026},
    EPRINT = {2605.10837},
ARCHIVEPREFIX = {arXiv},
PRIMARYCLASS = {math.DG},
      NOTE = {\href{https://arxiv.org/abs/2605.10837}{arXiv:2605.10837}},
       URL = {https://arxiv.org/abs/2605.10837},
}

@preamble{"\providecommand{\noopsort}[1]{}"}

@misc {HP2610a,
    AUTHOR = {Huang, Shaochuang and Peng, Zhuo},
     TITLE = {Strong uniqueness for instantaneously complete
            {C}hern--{R}icci flow},
      YEAR = {2026{\noopsort{2610.08233}}},
    EPRINT = {2610.08233},
ARCHIVEPREFIX = {arXiv},
PRIMARYCLASS = {math.DG},
      NOTE = {\href{https://arxiv.org/pdf/2610.08233}{arXiv:2610.08233}},
       URL = {https://arxiv.org/abs/2610.08233},
}

@misc {HP2610b,
    AUTHOR = {Huang, Shaochuang and Peng, Zhuo},
     TITLE = {Pseudolocality and strong uniqueness for complete
              {R}icci flows},
      YEAR = {2026{\noopsort{2610.18364}}},
    EPRINT = {2610.18364},
ARCHIVEPREFIX = {arXiv},
PRIMARYCLASS = {math.DG},
      NOTE = {\href{https://arxiv.org/abs/2610.18364}{arXiv:2610.18364}},
}

@misc {HY2610a,
    AUTHOR = {He, Weiyong and Yan, Longhuan},
     TITLE = {Pseudolocality of {$G_2$}-{L}aplacian flow},
      YEAR = {2026},
    EPRINT = {2610.38408},
ARCHIVEPREFIX = {arXiv},
PRIMARYCLASS = {math.DG},
      NOTE = {\href{https://arxiv.org/abs/2610.38408}{arXiv:2610.38408}},
       URL = {https://arxiv.org/abs/2610.38408},
}

@misc {Perelman0211,
     TITLE = {The entropy formula for the {R}icci flow and its geometric
              applications},
    AUTHOR = {Grisha Perelman},
      YEAR = {2002},
    EPRINT = {math/0211159},
ARCHIVEPREFIX = {arXiv},
PRIMARYCLASS = {math.DG},
       URL = {https://arxiv.org/abs/math/0211159},
      NOTE = {\href{https://arxiv.org/pdf/math/0211159}{arXiv:math/0211159}},
}

@misc {Wang2010,
     TITLE = {The local entropy along {R}icci flow---{P}art {B}: the
              pseudo-locality theorems},
    AUTHOR = {Bing Wang},
      YEAR = {2020},
    EPRINT = {2010.09981v1},
ARCHIVEPREFIX = {arXiv},
PRIMARYCLASS = {math.DG},
       URL = {https://arxiv.org/abs/2010.09981v1},
      NOTE = {\href{https://arxiv.org/pdf/2010.09981v1}{arXiv:2010.09981v1}},
}

@article {AC92JDG,
    AUTHOR = {Anderson, Michael T. and Cheeger, Jeff},
     TITLE = {{$C^\alpha$}-compactness for manifolds with {R}icci curvature
              and injectivity radius bounded below},
   JOURNAL = {J. Differential Geom.},
  FJOURNAL = {Journal of Differential Geometry},
    VOLUME = {35},
      YEAR = {1992},
    NUMBER = {2},
     PAGES = {265--281},
      ISSN = {0022-040X,1945-743X},
   MRCLASS = {53C23 (53C21)},
  MRNUMBER = {1158336},
MRREVIEWER = {Xiao\ Wei\ Peng},
       URL = {http://projecteuclid.org/euclid.jdg/1214448075},
}

@book {CGIKLN10Book,
    AUTHOR = {Chow, Bennett and Chu, Sun-Chin and Glickenstein, David and
              Guenther, Christine and Isenberg, James and Ivey, Tom and
              Knopf, Dan and Lu, Peng and Luo, Feng and Ni, Lei},
     TITLE = {The {R}icci flow: techniques and applications. {P}art {III}.
              {G}eometric-analytic aspects},
    SERIES = {Mathematical Surveys and Monographs},
    VOLUME = {163},
 PUBLISHER = {American Mathematical Society, Providence, RI},
      YEAR = {2010},
     PAGES = {xx+517},
      ISBN = {978-0-8218-4661-2},
   MRCLASS = {53C44 (35K08 35K55)},
  MRNUMBER = {2604955},
MRREVIEWER = {James\ Alexander\ McCoy},
       DOI = {10.1090/surv/163},
       URL = {https://doi.org/10.1090/surv/163},
}

@article {CGT82JDG,
    AUTHOR = {Cheeger, Jeff and Gromov, Mikhail and Taylor, Michael},
     TITLE = {Finite propagation speed, kernel estimates for functions of the
              {L}aplace operator, and the geometry of complete {R}iemannian
              manifolds},
   JOURNAL = {J. Differential Geometry},
  FJOURNAL = {Journal of Differential Geometry},
    VOLUME = {17},
      YEAR = {1982},
    NUMBER = {1},
     PAGES = {15--53},
      ISSN = {0022-040X,1945-743X},
   MRCLASS = {58G30 (53C21)},
  MRNUMBER = {658471},
MRREVIEWER = {Helga\ Baum},
       URL = {http://projecteuclid.org/euclid.jdg/1214436699},
}

@article {Chen09JDG,
    AUTHOR = {Chen, Bing-Long},
     TITLE = {Strong uniqueness of the {R}icci flow},
   JOURNAL = {J. Differential Geom.},
  FJOURNAL = {Journal of Differential Geometry},
    VOLUME = {82},
      YEAR = {2009},
    NUMBER = {2},
     PAGES = {363--382},
      ISSN = {0022-040X,1945-743X},
   MRCLASS = {53C44},
  MRNUMBER = {2520796},
MRREVIEWER = {Weimin\ Sheng},
       URL = {http://projecteuclid.org/euclid.jdg/1246888488},
}

@article {CM20IMRN,
    AUTHOR = {Cavalletti, Fabio and Mondino, Andrea},
     TITLE = {Almost {E}uclidean isoperimetric inequalities in spaces
              satisfying local {R}icci curvature lower bounds},
   JOURNAL = {Int. Math. Res. Not. IMRN},
  FJOURNAL = {International Mathematics Research Notices. IMRN},
      YEAR = {2020},
    NUMBER = {5},
     PAGES = {1481--1510},
      ISSN = {1073-7928,1687-0247},
   MRCLASS = {53C21},
  MRNUMBER = {4073947},
MRREVIEWER = {Isabel\ M. C. Salavessa},
       DOI = {10.1093/imrn/rny070},
       URL = {https://doi.org/10.1093/imrn/rny070},
}

@article {CMZ23JFA,
    AUTHOR = {Chan, Pak-Yeung and Ma, Zilu and Zhang, Yongjia},
     TITLE = {A local {S}obolev inequality on {R}icci flow and its
              applications},
   JOURNAL = {J. Funct. Anal.},
  FJOURNAL = {Journal of Functional Analysis},
    VOLUME = {285},
      YEAR = {2023},
    NUMBER = {5},
     PAGES = {Paper No. 109995, 36},
      ISSN = {0022-1236,1096-0783},
   MRCLASS = {53E20 (35K55 46E35)},
  MRNUMBER = {4591325},
MRREVIEWER = {Fr\'ed\'eric\ Robert},
       DOI = {10.1016/j.jfa.2023.109995},
       URL = {https://doi.org/10.1016/j.jfa.2023.109995},
}

@article {CTY11CJM,
    AUTHOR = {Chau, Albert and Tam, Luen-Fai and Yu, Chengjie},
     TITLE = {Pseudolocality for the {R}icci flow and applications},
   JOURNAL = {Canad. J. Math.},
  FJOURNAL = {Canadian Journal of Mathematics. Journal Canadien de
              Math\'ematiques},
    VOLUME = {63},
      YEAR = {2011},
    NUMBER = {1},
     PAGES = {55--85},
      ISSN = {0008-414X,1496-4279},
   MRCLASS = {53C44 (53C55)},
  MRNUMBER = {2779131},
MRREVIEWER = {Takumi\ Yokota},
       DOI = {10.4153/CJM-2010-076-2},
       URL = {https://doi.org/10.4153/CJM-2010-076-2},
}

@article {Hamilton95AJM,
    AUTHOR = {Hamilton, Richard S.},
     TITLE = {A compactness property for solutions of the {R}icci flow},
   JOURNAL = {Amer. J. Math.},
  FJOURNAL = {American Journal of Mathematics},
    VOLUME = {117},
      YEAR = {1995},
    NUMBER = {3},
     PAGES = {545--572},
      ISSN = {0002-9327,1080-6377},
   MRCLASS = {53C21 (58E11 58G30)},
  MRNUMBER = {1333936},
MRREVIEWER = {Ben\ Andrews},
       DOI = {10.2307/2375080},
       URL = {https://doi.org/10.2307/2375080},
}

@article {KP11MathZ,
    AUTHOR = {Kuwada, Kazumasa and Philipowski, Robert},
     TITLE = {Non-explosion of diffusion processes on manifolds with
              time-dependent metric},
   JOURNAL = {Math. Z.},
  FJOURNAL = {Mathematische Zeitschrift},
    VOLUME = {268},
      YEAR = {2011},
    NUMBER = {3-4},
     PAGES = {979--991},
      ISSN = {0025-5874,1432-1823},
   MRCLASS = {58J65 (53C44 60J60)},
  MRNUMBER = {2818739},
MRREVIEWER = {Ming\ Liao},
       DOI = {10.1007/s00209-010-0704-7},
       URL = {https://doi.org/10.1007/s00209-010-0704-7},
}

@article {Rothaus81JFA,
    AUTHOR = {Rothaus, O. S.},
     TITLE = {Logarithmic {S}obolev inequalities and the spectrum of
              {S}chr\"odinger operators},
   JOURNAL = {J. Functional Analysis},
  FJOURNAL = {Journal of Functional Analysis},
    VOLUME = {42},
      YEAR = {1981},
    NUMBER = {1},
     PAGES = {110--120},
      ISSN = {0022-1236},
   MRCLASS = {58G32 (58E30 60J60 81C10)},
  MRNUMBER = {620582},
MRREVIEWER = {Yu.\ L.\ Daletski\u i},
       DOI = {10.1016/0022-1236(81)90050-1},
       URL = {https://doi.org/10.1016/0022-1236(81)90050-1},
}

@article {Shi89JDG,
    AUTHOR = {Shi, Wan-Xiong},
     TITLE = {Deforming the metric on complete {R}iemannian manifolds},
   JOURNAL = {J. Differential Geom.},
  FJOURNAL = {Journal of Differential Geometry},
    VOLUME = {30},
      YEAR = {1989},
    NUMBER = {1},
     PAGES = {223--301},
      ISSN = {0022-040X,1945-743X},
   MRCLASS = {58G30 (53C20 58D25 58G11)},
  MRNUMBER = {1001277},
MRREVIEWER = {Friedbert\ Pr\"ufer},
       URL = {http://projecteuclid.org/euclid.jdg/1214443292},
       DOI = {10.4310/jdg/1214443292},
}

@article {ST22JDG,
    AUTHOR = {Simon, Miles and Topping, Peter M.},
     TITLE = {Local control on the geometry in 3{D} {R}icci flow},
   JOURNAL = {J. Differential Geom.},
  FJOURNAL = {Journal of Differential Geometry},
    VOLUME = {122},
      YEAR = {2022},
    NUMBER = {3},
     PAGES = {467--518},
      ISSN = {0022-040X,1945-743X},
   MRCLASS = {53E20},
  MRNUMBER = {4544560},
MRREVIEWER = {Keaton\ Naff},
       DOI = {10.4310/jdg/1675712996},
       URL = {https://doi.org/10.4310/jdg/1675712996},
}

@article {Topping14Crelle,
    AUTHOR = {Topping, Peter M.},
     TITLE = {Remarks on {H}amilton's compactness theorem for {R}icci flow},
   JOURNAL = {J. Reine Angew. Math.},
  FJOURNAL = {Journal f\"ur die Reine und Angewandte Mathematik. [Crelle's
              Journal]},
    VOLUME = {692},
      YEAR = {2014},
     PAGES = {173--191},
      ISSN = {0075-4102,1435-5345},
   MRCLASS = {53C44},
  MRNUMBER = {3274551},
MRREVIEWER = {Sylvain\ Maillot},
       DOI = {10.1515/crelle-2012-0079},
       URL = {https://doi.org/10.1515/crelle-2012-0079},
}

@article {TW15JAMS,
    AUTHOR = {Tian, Gang and Wang, Bing},
     TITLE = {On the structure of almost {E}instein manifolds},
   JOURNAL = {J. Amer. Math. Soc.},
  FJOURNAL = {Journal of the American Mathematical Society},
    VOLUME = {28},
      YEAR = {2015},
    NUMBER = {4},
     PAGES = {1169--1209},
      ISSN = {0894-0347,1088-6834},
   MRCLASS = {53C25 (35R01 53C21)},
  MRNUMBER = {3369910},
MRREVIEWER = {Gordon\ Craig},
       DOI = {10.1090/jams/834},
       URL = {https://doi.org/10.1090/jams/834},
}

@article {Wang18CambJ,
    AUTHOR = {Wang, Bing},
     TITLE = {The local entropy along {R}icci flow {P}art {A}: the
              no-local-collapsing theorems},
   JOURNAL = {Camb. J. Math.},
  FJOURNAL = {Cambridge Journal of Mathematics},
    VOLUME = {6},
      YEAR = {2018},
    NUMBER = {3},
     PAGES = {267--346},
      ISSN = {2168-0930,2168-0949},
   MRCLASS = {53C44 (32J27 53C25)},
  MRNUMBER = {3855081},
MRREVIEWER = {Hung\ Thanh\ Tran},
       DOI = {10.4310/CJM.2018.v6.n3.a2},
       URL = {https://doi.org/10.4310/CJM.2018.v6.n3.a2},
}

@article {Zhang12JFA,
    AUTHOR = {Zhang, Qi S.},
     TITLE = {Extremal of log {S}obolev inequality and {$W$} entropy on
              noncompact manifolds},
   JOURNAL = {J. Funct. Anal.},
  FJOURNAL = {Journal of Functional Analysis},
    VOLUME = {263},
      YEAR = {2012},
    NUMBER = {7},
     PAGES = {2051--2101},
      ISSN = {0022-1236,1096-0783},
   MRCLASS = {53Cxx},
  MRNUMBER = {2956934},
       DOI = {10.1016/j.jfa.2012.07.005},
       URL = {https://doi.org/10.1016/j.jfa.2012.07.005},
}

\end{document}